\documentclass[11pt,a4paper]{article}

\usepackage[T1]{fontenc}
\usepackage{amsmath,amssymb,amsthm}
\usepackage{mathptmx,courier,indentfirst}
\usepackage[final,protrusion=true,expansion=true]{microtype}
\usepackage{needspace}
\usepackage[hidelinks,hyperfootnotes=false]{hyperref}

\hypersetup{
    pdftitle={Minimal spectral radius of maximal planar graphs--I},
    pdfauthor={***}
}

\newcommand{\E}{\mathcal E}
\newcommand{\Q}{Q}
\newcommand{\one}{\mathbf{1}}
\DeclareSymbolFont{boldgreek}{OML}{cmm}{b}{it}
\DeclareMathSymbol{\veta}{\mathord}{boldgreek}{"11}
\DeclareMathSymbol{\vmu}{\mathord}{boldgreek}{"16}
\DeclareMathSymbol{\vnu}{\mathord}{boldgreek}{"17}
\DeclareMathSymbol{\vxi}{\mathord}{boldgreek}{"18}
\DeclareMathSymbol{\vphi}{\mathord}{boldgreek}{"1E}
\DeclareMathOperator{\Area}{Area}
\DeclareMathOperator{\diam}{diam}
\DeclareMathOperator{\dist}{dist}
\newcommand{\T}{\mathcal{T}}
\newcommand{\kap}{\kappa}

\newtheorem{theorem}{Theorem}[section]
\newtheorem{lemma}[theorem]{Lemma}
\newtheorem{corollary}[theorem]{Corollary}
\newtheorem{proposition}[theorem]{Proposition}

\allowdisplaybreaks[2]
\makeatletter
\renewcommand{\maketitle}{%
  \par
  \begingroup
    \renewcommand{\thefootnote}{\fnsymbol{footnote}}%
    \centering
    \vspace*{.55\baselineskip}%
    {\LARGE\@title\par}%
    \vspace{1.1\baselineskip}%
    {\large
      \begin{tabular}[t]{c}
        \@author
      \end{tabular}\par}%
    \vspace{1.45\baselineskip}%
    \@thanks
  \endgroup
  \setcounter{footnote}{0}%
  \global\let\@thanks\@empty
}
\makeatother

\begin{document}

\title{Minimal spectral radius of maximal planar graphs--I}
\author{%
  Zhenzhen Lou\thanks{%
    School of Mathematics, University of Shanghai for Science
    and Technology, Shanghai 200093, China, and Extremal
    Combinatorics and Probability Group (ECOPRO),
    Institute for Basic Science (IBS), Daejeon, South Korea.
    E-mail address: \href{mailto:louzz@usst.edu.cn}
    {\texttt{louzz@usst.edu.cn}}.%
  },\quad
  Suil O\thanks{%
 Department of Applied Mathematics and Statistics,
 The State University of New York, Korea, Incheon 21985, Korea
 E-mail address: \href{mailto:suil.o@sunykorea.ac.kr}
    {\texttt{suil.o@sunykorea.ac.kr}}.%
  },\quad
  Mingqing Zhai\thanks{%
    Corresponding author.
    School of Mathematics and Statistics,
    Nanjing University of Science and Technology.
    E-mail address: \href{mailto:mqzhai@njust.edu.cn}
    {\texttt{mqzhai@njust.edu.cn}}.%
  }%
}

\date{}
\maketitle

\noindent{\large\bfseries Abstract}\par\smallskip
\noindent 
Let $\rho(n)$ be the minimum spectral radius of an
$n$-vertex maximal planar graph. We show that
\[
 \rho(n)=6-\frac{40\pi\sqrt3}{n\log n}
              +O\!\Big(\frac{1}{n(\log n)^2}\Big).
\]
For all sufficiently large $n$, every minimizer has exactly twelve
vertices of degree five and all other vertices of degree six;
hence its planar dual is a fullerene.
Any two five-valent vertices are at graph distance at least $a\sqrt n$.
Both conclusions also hold for any $n$-vertex maximal planar graph
whose spectral radius is within $\epsilon/[n(\log n)^2]$ of the minimum,
where $a,\epsilon>0$ are absolute constants. We first show that
the vertices of degree different from six form twelve well-separated
clusters in any graph sufficiently close to the minimum. A potential
on the triangular lattice gives the leading constant and the Perron
vector estimates needed to replace each cluster by a single five-valent
vertex. We then restore the order by transferring vertex values between
two nearby triangulations.


\section{Introduction}

For a simple finite graph $G$, 
let $A(G)$ denote the adjacency matrix of $G$ and let $\rho(G)$ be the largest eigenvalue of $A(G)$. 
A planar graph is \emph{maximal planar}
if adding any missing edge makes it nonplanar. Write $\T_n$ for the
family of such graphs on $n\ge3$ vertices and define
$\rho(n)=\min_{G\in\T_n}\rho(G)$. For $n\ge4$, the graphs in $\T_n$
are exactly the simple triangulations of the sphere. 
By Euler's formula, each has $3n-6$ edges.

S.~O~\cite{O} showed that the square of the $n$-vertex path 
is the unique maximal outerplanar graph with the minimum spectral radius for each $n\ge3$.
For maximal planar graphs, he found the minimizers for
$6\le n\le12$ by exhaustive computer enumeration and posed the general problem in
\cite[Question~4.1]{O}. Here we characterize the degree sequence of every minimizer for all sufficiently large $n$. 
We also prove that vertices of smaller degrees cannot lie close to one another.

\begin{theorem}\label{thm:degrees}
There are absolute constants $a,\epsilon>0$ and $n_0$ such that, for all $n\ge n_0$, 
every $G\in\T_n$ satisfying $\rho(G)\le\rho(n)+\epsilon\big/\big(n(\log n)^2\big)$ 
has exactly twelve vertices of degree five and all other vertices of degree six. 
Any two vertices of degree five are of graph distance at least $a\sqrt n$. In particular, 
every minimizer enjoys this property.
\end{theorem}

Hong~\cite{Hong93} asked whether, among connected graphs with a fixed number of vertices and edges, 
every graph achieving minimum spectral radius has maximum and minimum degrees differing by at most one.
Cioab\u{a}, Gupta, and Marques~\cite{CGM} verified this for several ranges of the parameters; see also \cite{Reti,KDSS}.
Theorem~\ref{thm:degrees} establishes this degree bound under the extra assumption of planarity, 
for graphs with exactly $3n-6$ edges.

The planar dual of a triangulation satisfying the degree conditions in Theorem~\ref{thm:degrees} is a fullerene: 
a 3-connected cubic planar graph whose faces are pentagons and hexagons. 
This dual has $2n-4$ vertices and exactly twelve pentagonal faces. 
Brinkmann and McKay~\cite{BM5} described a constructive method to generate triangulations of minimum degree 5. 
Goedgebeur and McKay~\cite{GM} showed that for every fixed $d$, 
there exist fullerenes whose pentagonal faces are pairwise at dual distance at least $d$, 
for all sufficiently large admissible orders. 
In Theorem \ref{thm:degrees}, the separation grows like $\sqrt{n}$.

For maximum spectral radius, early bounds for planar graphs appear in \cite{SW,Hong88,CV,EZ}. 
Boots and Royle~\cite{BR} and, independently, Cao and Vince~\cite{CV} conjectured that for \(n\ge 9\), 
the unique maximizer is the join of an edge and a path on \(n-2\) vertices. 
Tait and Tobin~\cite{TT} established this for all sufficiently large $n$, 
while Liu, Ning, and Wang~\cite{LNW} resolved the conjecture for the full range of $n$. 
Related problems for outerplanar graphs and planar graphs with forbidden subgraphs are treated in \cite{LN,FLS,WHL}. 
For the minimum spectral radius, the path is extremal among all connected graphs of fixed order~\cite{CS}. 
We refer to \cite{KKKO,CZ} for saturated graphs and \cite{BS,Stev} for other problems.

Write \(d_G(v)\) for the degree of a vertex $v$, and \(\delta(G),\Delta(G)\) for the minimum and maximum degrees of $G$.
By the Perron--Frobenius theorem, every connected graph $G$ has a positive unit eigenvector associated with $\rho(G)$, 
known as the \emph{Perron vector} of $G$. For \(G\in\mathcal T_n\), the average degree yields \(\rho(G)\ge 6-12/n\). 
Using \(\sum_v d_G(v)=6n-12\) and a degree-squared bound $\rho(G)^2\ge\frac1n\sum_v d_G(v)^2$ from~\cite{Hofmeister}, 
we obtain
$$n\rho(G)^2\ge \sum_{v\in V(G)} d_G(v)^2
=36n-132+\sum_{v\in V(G)}(d_G(v)-5)(d_G(v)-6)\ge 36n-132.$$
Equality here forces every degree to belong to \(\{5,6\}\). 
If $p$ vertices have degree five, then \(5p+6(n-p)=6n-12\), 
so \(p=12\). This motivates the degree sequence described in Theorem~\ref{thm:degrees}. 
Our next result determines the order of magnitude of the gap between $\rho(n)$ and six.

\begin{theorem}\label{thm:main}
As $n\to\infty$ through the integers,
\[
 \rho(n)=6-\frac{40\pi\sqrt3}{n\log n}
              +O\!\Big(\frac{1}{n(\log n)^2}\Big).
\]
\end{theorem}

Even for graphs in $\mathcal T_n$ with this degree sequence, 
the gap \(6-\rho(G)\) can be far smaller than the bound given in Theorem~\ref{thm:main}. 
For \(k\ge 3\), take $k$ disjoint 6-cycles. For each \(1\le j<k\), 
join vertex $i$ of cycle $j$ to vertices $i$ and \(i+1\) of cycle \(j+1\), with indices taken modulo six. 
These edges triangulate the annulus between successive cycles. 
Cap each end cycle with a new vertex adjacent to all six of its vertices. 
The resulting triangulation \(T_k\) has \(n=6k+2\) vertices. 
The twelve vertices on the two end 6-cycles have degree five, 
and all remaining vertices have degree six.

Set $\beta=\pi/(k-1)$ and assign $u_j=\sin((j-1)\beta)$ to every
vertex of cycle $j$ and zero to both cap vertices. The resulting
vector vanishes at all vertices of degree five. By expanding the
squares as in \eqref{eq:form}, its Rayleigh quotient for $6I-A(T_k)$ is
\[
 \frac{12\sum_{j=1}^{k-1}(u_j-u_{j+1})^2}
      {6\sum_{j=1}^k u_j^2}
 =\frac{2\sum_{j=2}^{k-1}u_j(2u_j-u_{j-1}-u_{j+1})}
        {\sum_{j=1}^k u_j^2}
 =4(1-\cos\beta).
\]
Indeed, only the twelve edges between each pair of consecutive cycles
contribute to the numerator, $u_1=u_k=0$, and
$u_{j-1}+u_{j+1}=2u_j\cos\beta$. Since $T_k$ is connected and
nonregular with maximum degree six, we obtain
$0<6-\rho(T_k)\le4(1-\cos\beta)=O(n^{-2})$.

For a vertex $v$ of $G$, define its \emph{degree deficit} by $\kap(v)=6-d_G(v)$. 
A vertex with nonzero deficit is called a \emph{defect}. Let $S(G)=\{v:\kap(v)\ne0\}$ and $\kap(U)=\sum_{v\in U}\kap(v)$ for $U\subseteq V(G)$. 
Thus $\kap(V(G))=12$ for \(G\in\mathcal T_n\). 
The distance between two sets is the minimum graph distance between their vertices, and all set diameters use distances in the full graph. 
When the faces are made unit equilateral triangles, 
the angle defect at $v$ is $\kap(v)\cdot\pi/3$. 
Thurston \cite{Thurston} investigated this geometry under the assumption that all deficits are nonnegative. 
In our subsequent stability result, deficits may be of either sign.

\begin{theorem}\label{thm:stability}
For every $K>0$, there exist constants $c,D>0$ and an integer $n_0$ such that the following holds for all $G\in\T_n$ with $n\ge n_0$. If
\begin{equation}\label{eq:near}
 \rho(G)\le 6-\frac{40\pi\sqrt3}{n\log n}+\frac{K}{n(\log n)^2},
\end{equation}
then $S(G)$ admits a partition into twelve nonempty sets $S_1,\ldots,S_{12}$ satisfying
\begin{equation}\label{eq:sep}
 \kap(S_i)=1,~~\diam_G(S_i)\le D ~~\mbox{and}~~
 \dist_G(S_i,S_j)\ge c\sqrt n\quad(i\ne j).
\end{equation}
The degree multiset of each $S_i$ belongs to the list
\begin{equation}\label{eq:types}
\begin{gathered}
 (5),~(5^2,7),~(5^3,7^2),~(5^4,7^3),~
 (4,7),~(4,5,7^2),~(8,5^3).
\end{gathered}
\end{equation}
In particular, $\sum_{v\in V(G)}\kap(v)^2\le84$, and at most twelve vertices have degree four or eight.
\end{theorem}

The list in \eqref{eq:types} provides necessary conditions. We do not claim that all seven types are realizable.

We outline the proofs. In Section~\ref{sec:universal} we group the defects into clusters
and use a logarithmic test vector to obtain a sharp upper bound for $6-\rho(G)$.
The lengths of the distance layers around $S(G)$ on the equilateral surface control
the energy of this vector. When two clusters lie close together, the layers become
shorter, which improves the bound.

In Section~\ref{sec:construction} we glue two lattice hexagons together to obtain
triangulations attaining the asymptotic bound for every sufficiently large order.
A lattice potential gives both the leading constant in Theorem~\ref{thm:main}
and a pointwise estimate for the Perron vector. We then use the improved bound
for nearby clusters and a sum of squares over triangular faces to prove
Theorem~\ref{thm:stability}.

A single vertex of degree five and a cluster with degree multiset $(5,5,7)$
have the same total deficit. Their local limits even coincide outside finite disks.
In Section~\ref{sec:cone} we compare the minima of
$\mathbf{z}^{\mathsf T}(tI-A)\mathbf{z}$ on such disks for $t$ near six,
with the same nonnegative boundary values prescribed on both disks.
Replacing each compound cluster by a single vertex of degree five may change
the order of the graph. In Section~\ref{sec:order} we use strong approximation
for a quadratic form and linear interpolation on triangular faces to restore
the prescribed order. Along a subsequence of any hypothetical sequence of
counterexamples to Theorem~\ref{thm:degrees}, the replacements decrease the
spectral radius by at least a positive constant times $1/[n(\log n)^2]$.
The cost of restoring the order is $o(1/[n(\log n)^2])$, giving the desired
contradiction. 

All logarithms are natural. The symbols \(c, C\) stand for positive constants that may vary from one occurrence to another.

\section{Degree defects and a sharp upper bound for \texorpdfstring{$6-\rho(G)$}{6 − ρ(G)}}\label{sec:universal}

Fix $G\in\T_n$, where $n\ge4$. 
Write $A=A(G)$, $S=S(G)$ and $d(v)=d_G(v)$ for simplicity. 
We use boldface for vectors and ordinary type for their entries.
For a vector $\mathbf{x}=(x_v)_{v\in V(G)}$ with real entries, we define
$\E(\mathbf{x})=\sum_{uv\in E(G)}(x_u-x_v)^2$ and $\Q(\mathbf{x})=\mathbf{x}^{\mathsf T}(6I-A)\mathbf{x}.$
Expanding the squares and applying the Rayleigh principle gives
\begin{equation}\label{eq:form}
 \Q(\mathbf{x})=\E(\mathbf{x})+\sum_{v\in V(G)}\kap(v)x_v^2~~~
 \mbox{and} ~~~6-\rho(G)=\min_{\mathbf{x}\ne\mathbf{0}}
          \frac{\Q(\mathbf{x})}{\|\mathbf{x}\|_2^2}.
\end{equation}
Let $\one$ be the all-ones vector and $\mathbf{e}_v$ the coordinate
vector at $v$. By Euler's formula, $\Q(\one)=\sum_v\kap(v)=12$.
Since $A_{vv}=0$, changing the entry at $v$ by $-b$ gives
\[
 \Q(\mathbf{x}-b\mathbf{e}_v)
 =\Q(\mathbf{x})-2b\bigl((6I-A)\mathbf{x}\bigr)_v+6b^2
 \qquad (b\in\mathbb R).
\]

\begin{lemma}\label{lem:bounded}
If $\rho(G)<6$, then $\sum_v\kap(v)^2\le142$, $|S|\le142$ and $\Delta(G)\le14$.
\end{lemma}
\begin{proof}
Since $\sum_v d(v)^2=\|A\one\|_2^2\le n\rho(G)^2<36n$ and $d(v)=6-\kap(v)$, we have
$\sum_v\kap(v)^2=\sum_v d(v)^2-36n+144<144$. This integer is even
because $\kap(v)^2\equiv\kap(v)\pmod 2$ and $\sum_v\kap(v)=12$. Therefore, it is at most $142$.
Each vertex in $S$ contributes at least one to the sum of squares,
so $|S|\le142$. To bound the maximum degree, note that every eigenvalue
of $6I-A$ is positive when $\rho(G)<6$. Since
$((6I-A)\one)_v=\kap(v)$, changing the $v$-entry of $\one$ to
$1-\kap(v)/6$ gives
$\Q(\one-\kap(v)\mathbf{e}_v/6)=12-\kap(v)^2/6>0$. Thus $|\kap(v)|<\sqrt{72}<9$. As $\kap(v)$ is an integer, we have
$d(v)=6-\kap(v)\le14$ for every vertex $v$.
\end{proof}

Replace each face of the planar triangulation $G$ with a unit equilateral triangle
and glue corresponding sides according to the incidences
in $G$. The resulting piecewise flat surface is denoted by
$M=M(G)$ and is topologically a sphere.
On the resulting surface $M$, the angle at every vertex $v$ of $G$ is $\theta_v=d(v)\cdot\pi/3$ and the
angle defect is $\omega_v=2\pi-\theta_v=\kap(v)\cdot\pi/3$. The cone points
are exactly the vertices in $S$, and 
$\sum_{s\in S}\omega_s=\frac{\pi}{3}\sum_{s\in S}\kappa(s)=\frac{\pi}{3}\times 12=4\pi$.

For any two points $p,q\in M$, the \emph{intrinsic distance} $d_M(p,q)$ is the infimum of the
lengths of polygonal paths from $p$ to $q$ whose segments each lie in a
single face. The intrinsic distance from $p$ to the defect set $S$ is defined as
\[
 d_M(p,S)=\min_{s\in S}d_M(p,s).
\]
This minimum exists because $S$ is finite and $\sum_{s\in S}\kap(s)=12$
ensures that $S$ is nonempty. By the triangle inequality,
$|d_M(p,S)-d_M(q,S)|\le d_M(p,q)$.

The surface $M$ is compact, since it is covered by the continuous images
of finitely many closed triangles. Any two points are joined by a
shortest path. Indeed, choose polygonal paths from $p$ to $q$ with lengths
tending to $d_M(p,q)$. Parametrize each path at constant speed on
$[0,1]$. The lengths are bounded, so the paths have a common
Lipschitz constant. By the
Arzelà--Ascoli theorem~\cite[Proposition~A.1.18]{Taylor}, a subsequence
converges uniformly to a path from $p$ to $q$. By lower semicontinuity
of length, its length is at most $d_M(p,q)$, and the reverse inequality
follows from the triangle inequality.
A shortest path is locally straight away from cone points. Near a
cone point that it meets, the path is radial on each side, since
length dominates the change of radius, with equality only along a ray.
Thus the path consists locally of finitely many straight segments in
faces, and compactness of $[0,1]$ gives a finite subdivision of the
whole path into such segments.

For any two vertices $u,v\in V(G)$, we have
\begin{equation}\label{eq:metric}
 d_M(u,v)\le\dist_G(u,v)\le2d_M(u,v).
\end{equation}
The first inequality follows by using graph paths. For the second,
first straighten the portion of a polygonal path between each entry
into a face and the next exit. Replace each resulting chord by a path
along the sides. If the endpoints lie on different sides at distances
$a,b$ from their common vertex, the segment has length
$\sqrt{a^2+b^2-ab}\ge(a+b)/2$. Thus the replacement at most doubles
the length. Removing backtracking along edges leaves a graph walk
between the two vertices. Taking the infimum gives the bound.

For a region $D$ on the surface $M$, write $\Area(D)$ for its
surface area.
Fix a vertex $v$ of $G$. In each triangular face containing $v$,
join the centre of the triangle to its three side midpoints. This
divides the triangle into three quadrilaterals, one at each vertex of the triangle.
Let $V_v$ be the region on $M$
obtained by taking the union of the quadrilaterals at $v$
in all triangular faces containing $v$.
 Each has area $\sqrt3/12$, and there are $d(v)$ such
quadrilaterals. Hence,
$\Area(V_v)=\frac{\sqrt3}{12}d(v)\ge\frac{\sqrt3}{4}.$
Every point of $V_v$ is within distance $1/\sqrt3$ of $v$ on $M$.
The interiors of the cells belonging to distinct vertices are disjoint.
When $d(v)=6$, the six quadrilaterals form a regular hexagon of area
$a_0=\sqrt3/2$.

\begin{lemma}\label{lem:growth}
Suppose $\rho(G)<6$, and for $t>0$, let
$$U(t):=\{p\in M:d_M(p,S)<t\}.$$
Then
$\Area(U(t))\le\pi(|S|-2)t^2\le140\pi t^2$.
For $t\ge1$, at most $Ct^2$ vertices lie at graph distance at most $t$
from a given vertex in $G$. The same bound holds for the number of vertices
at graph distance at most $t$ from $S$ in $G$.
\end{lemma}
\begin{proof}
Take $p\in U(t)\setminus S$ and choose $s\in S$ with
$d_M(p,s)=d_M(p,S)$. A shortest path from $s$ to $p$ cannot pass
through another point of $S$ in its interior, since that point would
be closer to $p$ than $s$ is. The path runs straight in flat coordinates
away from $s$ and has length less than $t$.

At $s$ the available directions have total angle $\theta_s$. Follow
the straight ray in each direction until length $t$ or until the ray
meets another cone point. In flat coordinates the area element at
radial distance $r$ and angle $\varphi$ is $r\,dr\,d\varphi$.
Some rays may cover the same part of the surface. Counting such parts
more than once gives an upper bound for the area reached from $s$.
Integrating over all directions and all $0<r<t$ gives
$\int_0^{\theta_s}\int_0^t r\,dr\,d\varphi=\frac12\theta_s t^2.$
The rays from all $s\in S$ reach every point of $U(t)\setminus S$.
Since $S$ has area zero and $\sum_{s\in S}\omega_s=4\pi$, we obtain
\[
 \Area\big(U(t)\big)\le\frac{t^2}{2}\sum_{s\in S}\theta_s
 =\pi\big(|S|-2\big)t^2\le140\pi t^2,
\]
where the last inequality follows from Lemma~\ref{lem:bounded}.

If $\dist_G(v,S)\le t$, then $d_M(v,S)\le t$ by
\eqref{eq:metric}. Every point of $V_v$ is less than $t+1$ from $S$.
The cells of all such vertices therefore lie in $U(t+1)$. Their
interiors are disjoint and each has area at least $\sqrt3/4$. Dividing
the area bound for $U(t+1)$ by $\sqrt3/4$ gives at most $Ct^2$ vertices
when $t\ge1$.

For a fixed vertex $x\notin S$, use the same argument with source set
$S\cup\{x\}$. The added source has angle $2\pi$, so its contribution
to the area bound at radius $t+1$ is at most $\pi(t+1)^2$.
The resulting neighbourhood contains the cells of all vertices $v$
with $\dist_G(v,x)\le t$. Dividing by $\sqrt3/4$ gives the same
order of bound. If $x\in S$, the bound already follows from the
neighbourhood of $S$.
\end{proof}

\begin{lemma}\label{lem:cores}
There is a positive integer $R_0$, independent of $G$ and $n$, such
that the following holds whenever $\rho(G)<6$. Form a graph $H$ with
vertex set $S$, joining $u$ and $v$ if $\dist_G(u,v)\le R_0$ and $u\ne v$.
Let $S_1,\ldots,S_k$ be the vertex sets of the connected components of
$H$. Then $\kap(S_i)\ge1$ and $\diam_G(S_i)\le141R_0$ for each $i$, and
$k\le12$. The diameter here is measured in $G$.
\end{lemma}
\begin{proof}
Take a nonempty set $T\subseteq S$ and a number $R>2$.
For each vertex $v$, let $t_v=\dist_G(v,T)$, the minimum number of
edges in a path from $v$ to a vertex of $T$. Define
$\mathbf y=(y_v)_{v\in V(G)}$ by
\[
 y_v=
 \begin{cases}
 1,&t_v\le1,\\
 1-\dfrac{\log t_v}{\log R},&1<t_v<R,\\
 0,&t_v\ge R.
 \end{cases}
\]

We bound $\E(\mathbf y)$ by a quantity independent of $T$ and
$G$. If $v,w$ are adjacent, then $|t_v-t_w|\le1$. If either vertex
belongs to $T$, both entries equal one. Otherwise put
$s=\min(t_v,t_w)\ge1$. When $s\ge R$ both entries are zero. For
$1\le s<R$ we have
\[
 \big|y_v-y_w\big|\le\frac{\log(1+1/s)}{\log R}
 \le\frac{1}{s\log R}.
\]
Group the remaining edges according to
$2^j\le s<2^{j+1}$, where $j\ge0$ and $2^j<R$. The nearer endpoint
lies within distance $2^{j+1}$ of $S$, because $T\subseteq S$.
Lemmas~\ref{lem:bounded} and~\ref{lem:growth} give at most $C4^j$
such edges: there are at most $C4^j$ possible endpoints and each
has degree at most 14. The sum of $(y_v-y_w)^2$ over one group is
at most $C/(\log R)^2$. There are $O(\log R)$ groups. Hence
\begin{equation}\label{eq:cutoffenergy}
 \E(\mathbf y)\le C/\log R.
\end{equation}

Choose a positive integer $R_0>2$ so large that
$C/\log R_0<1/6$. This choice is independent of $G$ and $T$.
Form $H$ as in the statement and fix one of its components $S_i$.
Take $T=S_i$ and $R=R_0$. Every vertex of $S\setminus S_i$ is
at distance greater than $R_0$ from $S_i$, so its entry is zero.
On $S_i$ and its neighbours the entries are one. Thus
$\Q(\mathbf y)=\E(\mathbf y)+\kap(S_i)$. For $u\in S_i$,
$((6I-A)\mathbf y)_u=6-d(u)=\kap(u)$.
Since $6I-A$ is positive definite, the formula for changing one
entry gives
\[
 0<\Q(\mathbf y-\kap(u)\mathbf e_u/6)
 =\E(\mathbf y)+\kap(S_i)-\kap(u)^2/6
 \le\E(\mathbf y)+\kap(S_i)-1/6.
\]
Here $\kap(u)$ is a nonzero integer. Since
$\E(\mathbf y)<1/6$, we get $\kap(S_i)>0$, and hence
$\kap(S_i)\ge1$. The components partition $S$ and their deficits
sum to twelve, so $k\le12$.

Any two vertices of $S_i$ are joined in $H$ by a simple path of
at most $|S|-1\le141$ edges. Each of these edges corresponds to a
path of length at most $R_0$ in $G$. Concatenating those paths
gives $\diam_G(S_i)\le141R_0$.
\end{proof}

We refer to the sets $S_1,\ldots,S_k$ from Lemma \ref{lem:cores} as \emph{defect clusters}. 
A defect cluster containing at least two vertices is said to be \emph{compound}.

To bound $6-\rho(G)$, we shall use a test vector whose entries depend on the
distance to $S$ on $M$. We first study the level sets of this distance.
Recall that every face of $M=M(G)$ is a unit equilateral triangle. Let $\Lambda\subset\mathbb{R}^2$ be the triangular
lattice, that is, the set of vertices of the tiling of the
plane by unit equilateral triangles.

We describe how to \emph{unfold a path} $P$ on $M$ into the plane.
Place one of the faces met by $P$ in the plane with its
vertices in $\Lambda$. Whenever $P$ crosses a common edge
into the next face, place that face on the opposite side
of the edge in the plane. Since all faces are unit
equilateral triangles, every vertex of each unfolded
triangle lies in $\Lambda$.
To see why a shortest path unfolds into a straight
segment, consider the following three types of regions
on $M$. The first is the interior of a triangular face.
The second is the interior of the union of two adjacent
faces, which unfolds into a rhombus. The third is the
interior of the union of the six faces incident with a
vertex of degree six, which unfolds into a regular
hexagon. We call each such region a \emph{flat chart}.

These flat charts cover $M\setminus S$. Indeed, every
point in the interior of a face or an edge lies in a
chart of the first or second type, respectively.
Every vertex outside $S$ has degree six and lies in a
chart of the third type. At a vertex of $S$, the total
angle of the incident faces differs from $2\pi$.
Thus no neighborhood of such a vertex is isometric
to a planar neighborhood.

Now fix $p\in M\setminus S$. Choose a face containing
$p$ and place it in the plane with its vertices in
$\Lambda$. Keep this placement fixed.
Let $P$ be a shortest path from $p$ to some $s\in S$,
whose interior contains no point of $S$.
The unfolding $\varphi(P)$ is a straight segment in the plane from the fixed image
$\varphi(p)$ of $p$ to the image of $s$.
Indeed, a shortest path $P$ is a geodesic, hence a straight segment in each flat chart. 
Since the flat coordinates of consecutive charts are related by a planar isometry, 
these unfolded segments may be glued together to form a single straight segment terminating at $z$. 
Unfolding is isometric, so the faces around $s$ open up at $z$ through total angle $\theta_s$, 
where $\theta_s$ is the cone angle of $M$ at $s$. 
Moreover, $z\in\Lambda$, since the vertices of each face meeting $P$ map to points of $\Lambda$.

Write $z\in\Lambda$ for the image of $s$ in this
unfolding. Since unfolding preserves length,
\begin{equation}\label{eq:zp}
|\varphi(p)-z|=d_M(p,s)\le \operatorname{diam}(M).
\end{equation}
Therefore, as $s$ and $P$ vary, all possible lattice
points $z$ lie in the same closed disk of radius
$\operatorname{diam}(M)$ centred at $\varphi(p)$.
This disk contains only finitely many points of
$\Lambda$. Thus only finitely many lattice points
$z$ can arise from these unfoldings.

Now, fix a flat chart $W$ with planar coordinate map $\varphi$,
and let $p\in W$ be arbitrary. 
For each $p\in W$, consider all shortest
paths from $p$ to $S$. Each such path has length $d_M(p,S)$ and
meets $S$ only at its terminating point $s$. We unfold these paths using
the fixed planar coordinates of $W$ on their initial segments.
Let $Z$ consist of the image points $z$ of $s$ obtained in this way from all $p\in W$
and all shortest paths from $p$ to $S$. Since $\varphi(W)$ is bounded and every
point of $Z$ lies within distance $\operatorname{diam}(M)$ of some
point of $\varphi(W)$, the preceding argument shows that $Z$ is finite.

We now claim that for each $p\in W$,
\begin{equation}\label{eq:zp1}
d_M(p,S)=\min_{z\in Z}|\varphi(p)-z|.
\end{equation}
In view of (\ref{eq:zp}), for every $p\in W$, there exists $z_0\in Z$ such that $|\varphi(p)-z_0|=d_M(p,S),$
and hence $\min_{z\in Z}|\varphi(p)-z|\leq d_M(p,S)$.
Therefore, it suffices to show that $d_M(p,S)\leq\min_{z\in Z}|\varphi(p)-z|$ uniformly over $p\in W$.

Set $F(p)=d_M(p,S)^2-|\varphi(p)|^2$.
For each $p\in W$, unfolding a shortest path from $p$ to $S$ gives
a point $z\in Z$ such that
$F(p)=|\varphi(p)-z|^2-|\varphi(p)|^2=|z|^2-2z\cdot\varphi(p)$.
Thus $F$ is continuous and agrees at each point $p$ with one of finitely
many affine functions in the planar coordinates of $W$.
Consider the restrictions of these affine functions to any nontrivial line
segment contained in $\varphi(W)$. 
We first identify any affine functions that coincide on the whole segment. 
The remaining distinct affine functions can intersect each other in at most one point within the segment. 
Between any two consecutive intersection points, 
continuity implies that $F$ must coincide with a single one of these affine functions. 
It follows that $F$ is piecewise affine along the segment in $\varphi(W)$.

We next show that $F$ is concave.
Fix a shortest path $P$ from $p\in W$ to $S$, and let $z\in Z$
be the image of its terminating point. 
Define $\mathbf{u}=(z-\varphi(p))/d_M(p,S)$.
Then $\mathbf{u}$ is the unit vector in the direction of the initial segment of $P$.
Choose $\delta>0$ sufficiently small so that the initial segment of $P$ from $p$ to $p_\delta$ 
has length $\delta$ and lies entirely in $W$,
where $\varphi(p_\delta)=\varphi(p)+\delta\mathbf{u}.$
For any unit vector $\mathbf{e}$ and sufficiently small $|t|$,
let $p_t\in W$ satisfy $\varphi(p_t)=\varphi(p)+t\mathbf{e}$.
Replacing only the initial segment of $P$ from $p$ to $p_\delta$ by the path whose unfolding is the segment joining
$\varphi(p_t)$ to $\varphi(p_\delta)$ gives
\begin{equation}\label{eq:last-step}
d_M(p_t,S)\le \big(d_M(p,S)-\delta\big)+\big|\varphi(p_t)-(\varphi(p)+\delta\mathbf{u})\big|
=\big(d_M(p,S)-\delta\big)+\big|t\mathbf{e}-\delta\mathbf{u}\big|.
\end{equation}
Equality holds at $t=0$. Squaring both sides of
\eqref{eq:last-step} and subtracting $|\varphi(p)+t\mathbf{e}|^2$,
we obtain
\[
F(p_t)\le
\bigl(d_M(p,S)-\delta+|\delta\mathbf{u}-t\mathbf{e}|\bigr)^2
-\big|\varphi(p)+t\mathbf{e}\big|^2.
\]
The two sides agree at $t=0$, and the derivative of the right-hand
side at $t=0$ is
$-2(d_M(p,S)\mathbf{u}+\varphi(p))\cdot\mathbf{e}
=-2z\cdot\mathbf{e}$.
Hence, the left-hand derivative of $F(p_t)$ at $t=0$ is at least
$-2z\cdot\mathbf{e}$, whereas its right-hand derivative is at most
$-2z\cdot\mathbf{e}$. Since $p$ and $\mathbf{e}$ are arbitrary,
the derivative cannot increase at any breakpoint. Thus $F$ is concave
along any segment in the planar coordinates of $W$.

Now take any $p'\in W$. By concavity and the preceding bound on
the right-hand derivative along the segment from $\varphi(p)$ to
$\varphi(p')$, we have
\[
F(p')\le F(p)-2z\cdot\big(\varphi(p')-\varphi(p)\big)
      =|z|^2-2z\cdot\varphi(p').
\]
It follows that $d_M(p',S)\le|\varphi(p')-z|$.
Since every $z\in Z$ arises from a shortest path beginning at some
point $p$ of $W$, this inequality holds for every $z\in Z$.
This proves the claim.

Given the finite set $Z$ in the plane, the \emph{Voronoi cell} of a point $z\in Z$ within $\varphi(W)$,
denoted by $\varphi_z(W)$,
is the set of points $x\in\varphi(W)$ whose Euclidean distance to $z$ is strictly smaller than the distance to any other $z'\in Z$.
The boundaries separating these cells are perpendicular bisectors of pairs of distinct points from $Z,$
which divide $\varphi(W)$ into finitely many polygons.
On each polygon $\varphi_z(W)$, the same lattice point $z\in Z$ realizes the minimum $\min_{z'\in Z} |\varphi(p)-z'|$.
By continuity, the identity $d_M(p,S)=|\varphi(p)-z|$ holds throughout the closed polygon.

Recall that the set $U(t)$ is defined as $\{p\in M:d_M(p,S)<t\}$.
For every $t>0$ and every flat chart $W$, the image
$\varphi(U(t)\cap W)$ is the intersection of $\varphi(W)$ with
the union of the open disks of radius $t$ centred at the points
of $Z$. Thus, near every point $p\in W$ satisfying $d_M(p,S)=t$, the set
$U(t)$ is locally a union of finitely many disks.

Consider the set $\{p\in M:d_M(p,S)=t\}$.
For every $t>0$, this set is precisely $\partial U(t)$, the boundary of $U(t)$.
To see this, take any point $p$ with $d_M(p,S)=t$. 
Along a shortest path from $p$ to $S$, points beyond $p$ lie in $U(t)$, 
so $p$ is a limit point of $U(t)$. 
Conversely, continuity of the intrinsic distance function implies that 
every boundary point of $U(t)$ satisfies $d_M(p,S)=t$.
Denote by $L(t)$ the length of $\partial U(t)$, 
with $L(t)=0$ when the boundary is empty.

In what follows, suppose $G\in\T_n$ with $\rho(G)<6$.
We shall also use the concavity of $F$ to estimate the variation
of $d_M(p,S)$ along the edges of $G$.

\begin{lemma}\label{lem:front}
For $t\ge R_0$, we have
$L(t)\le 2\pi\cdot\max\{k-2,0\}\,t+C$, where the coefficient of $t$ is at most
$20\pi$, and at most $18\pi$ if $k\le11$. If $k=12$ and two clusters
belong to the same component of $U(s)$ for some $s\ge R_0$, then 
\[ L(t)\le20\pi t+C-2\pi\cdot\max\{t-s,0\}.\]
\end{lemma}
\begin{proof}
The contribution of a polygon to $L(t)$ is $t$ times the angular measure
of its intersection with the circle of radius $t$ about its image $z$.
At a fixed positive radius, only finitely many directions meet a
polygon side on that circle. In every other direction membership in
the polygon is locally constant as the radius varies. Thus the angular
measure is continuous by bounded convergence. The length tends to zero
as $t\downarrow0$. The contributions add since overlaps have length
zero. Except for finitely many radii, the boundary consists of
circular arcs with smoothly moving endpoints meeting at re-entrant
corners. In fact it suffices to exclude circles through polygon vertices
or tangent to polygon sides, tangencies of distinct circles and triple
intersections. In each chart a triple of distinct centres determines
at most one common circumradius. Call all other positive radii
\emph{regular}. At such radii the boundary, if nonempty, is a finite
union of disjoint simple closed curves, since locally it is a smooth
arc or the boundary of the union of two transversely intersecting disks.

At a regular radius with $U(t)\ne M$, orient the boundary with $U(t)$
on the left and write its corner angles as $\pi+2\alpha$,
$0<\alpha<\pi/2$. With angular endpoints fixed, an arc contributes
its turning angle to the derivative of its length. At a corner the two
outward normals make an angle $2\alpha$. If the distance between the
centres is $d$, the triangle of sides $t,t,d$ has angle $2\alpha$ at the
intersection, so $\sin\alpha=d/(2t)$.  On either circle the arc
covered by the other disk has angular half-width
$\beta=\arccos(d/(2t))$. Thus, the moving endpoint shortens each
exposed arc at rate $t\beta'(t)=\tan\alpha$. At a smooth subdivision
point the endpoint terms cancel.
For clarity, an exposed arc with angular width $\gamma(t)$ has length $t\gamma(t)$, whose derivative is $\gamma(t)+t\gamma'(t)$. At a
corner the loss in angular width on each of the two incident circles
is $\beta'(t)$ per unit increase in radius. Differentiating gives
$t\beta'(t)=d/\sqrt{4t^2-d^2}=\tan\alpha$. Artificial subdivisions
of a smooth arc contribute opposite endpoint terms and cancel.
Thus, the derivative and the total boundary turning satisfy
\[
 L'(t)=L(t)/t-2\sum\tan\alpha,\qquad
 L(t)/t-2\sum\alpha=2\pi\chi(U(t))-\sum_{v\in S}\omega_v .
\]
Here $\chi$ denotes Euler characteristic. For the second identity,
approximate the arcs by inscribed polygonal chains, keeping the
corners. A sufficiently fine approximation preserves the topology
and avoids all cone points on the boundary. Triangulate the resulting
region, retaining the cone points. With $v_i$ interior vertices, $v_b$
boundary vertices, $e$ edges and $f$ triangles, we have $3f=2e-v_b$.
Euler's formula gives $2\pi v_i+\pi v_b-\pi f=2\pi\chi$. Since the
triangles have angle sum $\pi f$ in total, the left side is the sum of
interior angle defects and exterior boundary angles. In the limit the
arcs contribute $L(t)/t$ to the latter sum and the corners contribute
$-2\sum\alpha$. 
All cone points are inside $U(t)$ for $t>0$, since they belong to $S$.
The sum of their signed angle defects is $4\pi$. The triangulation
argument applies to each component of the region and the Euler
characteristics add. Substituting the second identity into the first gives
$L'(t)=2\pi\chi(U(t))-4\pi-2\sum(\tan\alpha-\alpha)$.
Since $\tan\alpha\ge\alpha$, we obtain $L'(t)\le2\pi\chi(U(t))-4\pi$.

While $U(t)$ is proper, each component at a regular radius has nonempty
boundary and hence Euler characteristic at most one. Following a
shortest path back to $S$ shows that each component contains a source. Thus $L'(t)\le2\pi(|S|-2)$, giving
$L(R_0)\le2\pi(|S|-2)R_0=O(1)$ since $L(0)=0$.
For $t\ge R_0$, each edge of the graph $H$ in Lemma~\ref{lem:cores} corresponds to a path lying in $U(t)$,
as every point on it is within $R_0/2$ of one endpoint. Hence there are
at most $k$ components. Every component contains a source, so enlarging
$t$ can only merge components. After two clusters meet there are at
most $k-1$ components. For $k=12$ this decreases the bound on $L'(t)$
from $20\pi$ to $18\pi$. Once $U(t)=M$, the length stays zero. Applying the mean value
theorem on the regular intervals and using continuity at their endpoints
proves both assertions.
\end{proof}

\begin{lemma}\label{lem:discrete}
Fix $a>\max\{R_0,4\}+2$ and let $R>a+2$, $\ell=\log(R/a)$.
Define the vector $\mathbf{x}$ by
\[
 x_v=\frac{1}{\ell}\log\!\Big(\frac1a\cdot\min\big\{R,\max\{a,d_M(v,S)\}\big\}\Big)
 \qquad(v\in V(G)).
\]
Then, with constants allowed to depend on $a$,
\begin{equation}\label{eq:discreteenergy}
 \ell^2\E(\mathbf{x})\le\sqrt3\int_a^R\frac{L(t)}{t^2}\,dt+C ~~~\mbox{and} ~~~
 \|\mathbf{x}\|_2^2\ge n-CR^2/\ell .
\end{equation}
\end{lemma}
\begin{proof}
Orient each edge with unequal endpoint values from the smaller value
at $v$ to the larger one at $w$. Then $d_M(w,S)>a$, $d_M(v,S)<R$ and
\[
 0<d_M(w,S)-d_M(v,S)\le d_M(v,w)\le1.
\]
Thus $a-1<d_M(v,S)<R$, so $v$ has degree six. At each such $v$ fix a
shortest path from $S$ with terminal unit direction $\mathbf{u}$.
For an outgoing edge in direction $\mathbf{e}$, the function
$t\mapsto d_M(v+t\mathbf{e},S)^2-t^2$ is concave on $[0,1]$ by the
rhombus chart and continuity at the endpoints. By \eqref{eq:last-step}
in the star of $v$, its right derivative at zero is at most
$2d_M(v,S)\,\mathbf{u}\cdot\mathbf{e}$. Hence
\begin{equation}\label{eq:radialstep}
 \begin{aligned}
 2d_M(v,S)\bigl(d_M(w,S)-d_M(v,S)\bigr)
 &\le d_M(w,S)^2-d_M(v,S)^2\\
 &\le 2d_M(v,S)\,\mathbf{u}\cdot\mathbf{e}+1.
 \end{aligned}
\end{equation}
Truncation can only decrease the positive logarithmic difference.
Using $\log t\le t-1$ and \eqref{eq:radialstep}, we obtain
\[
 \begin{aligned}
 0<\ell(x_w-x_v)
 &\le\log\frac{d_M(w,S)}{d_M(v,S)}
 \le\frac{d_M(w,S)-d_M(v,S)}{d_M(v,S)}\\
 &\le\frac{(\mathbf{u}\cdot\mathbf{e})_+}{d_M(v,S)}
          +\frac{1}{2d_M(v,S)^2}.
 \end{aligned}
\]
Squaring and using $|\mathbf{u}\cdot\mathbf{e}|\le1$ gives
\[
 \ell^2(x_w-x_v)^2\le
 \frac{(\mathbf{u}\cdot\mathbf{e})_+^2}{d_M(v,S)^2}
 +\frac{C}{d_M(v,S)^3}.
\]
The six unit directions have angles $m\pi/3$, $0\le m<6$, after a
rotation of coordinates. Summing their outer products gives $3I_2$.
Consequently $\sum_{\mathbf{e}}(\mathbf{u}\cdot\mathbf{e})^2=3$.
For each opposite pair exactly one of the two scalar products is
positive unless both vanish. Hence
$\sum_{\mathbf{e}}(\mathbf{u}\cdot\mathbf{e})_+^2=3/2$.
We use the same $\mathbf{u}$ for every outgoing edge at $v$, and count
each edge on which $\mathbf{x}$ changes exactly once.

By \eqref{eq:metric}, $d_M(v,S)<t$ implies $\dist_G(v,S)<2t$.
The constant in the resulting counting bound is absolute, since
$|S|\le142$.
Thus $\#\{v:d_M(v,S)<t\}=O(t^2)$ for $t\ge1$ by Lemma~\ref{lem:growth}.
The vertices with $2^j\le d_M(v,S)<2^{j+1}$ contribute at most
$O(4^j2^{-3j})$ to $\sum_{d_M(v,S)>a-1}d_M(v,S)^{-3}$.
Summing over $j\ge0$ shows that the total error is $O(1)$.

For $p\in V_v$ we have $|d_M(p,S)-d_M(v,S)|\le d_M(p,v)\le1/\sqrt3$.
If $a-1<d_M(v,S)<R$, the mean value theorem therefore allows us to
replace $d_M(v,S)^{-2}$ by the average of $d_M(p,S)^{-2}$ over $V_v$
with error $O(d_M(v,S)^{-3})$. These cells have area $a_0$ and lie in
$\{p\in M:a-2<d_M(p,S)<R+1\}$. Using their disjoint interiors and
polar coordinates about the fixed image in each polygon gives
\[
 \begin{aligned}
 \ell^2\E(\mathbf{x})
 &\le\frac32\sum_{a-1<d_M(v,S)<R}\frac{1}{d_M(v,S)^2}+C
 \le\frac{3}{2a_0}\int_{a-2}^{R+1}\frac{L(t)}{t^2}\,dt+C.
 \end{aligned}
\]
Here the polar area element is $t\,dt\,d\varphi$, and the arc lengths
at radius $t$ sum to $L(t)$. Since $3/(2a_0)=\sqrt3$ and
$L(t)\le20\pi t+C$ on this range, the extra end intervals cost $O(1)$.
Finally, $1-x_v$ is the integral of $1/(\ell t)$ over those
$t\in[a,R]$ with $d_M(v,S)<t$. Hence
\[
 \sum_v(1-x_v)=\ell^{-1}\int_a^R\#\{v:d_M(v,S)<t\}\,\frac{dt}{t}
 \le CR^2/\ell .
\]

The inequality $x_v^2\ge 1-2(1-x_v)$ proves the norm bound.
\end{proof}

\begin{proposition}\label{prop:universal}
Uniformly for $G\in\T_n$ as $n\to\infty$,
\begin{equation}\label{eq:universal}
 6-\rho(G)\le\frac{40\pi\sqrt3}{n\log n}
                   +O\!\big(\frac{1}{n(\log n)^2}\big).
\end{equation}
When $\rho(G)<6$ and there are at most eleven defect clusters, the
coefficient $40\pi\sqrt3$ can be replaced by $36\pi\sqrt3$.
Fix an absolute $a>\max\{R_0,4\}+2$. For sufficiently large $n$ put
$R=\sqrt n$ and $\ell=\log(R/a)$. If two of twelve clusters lie in
the same component of $U(s)$ for $a\le s\le R$, then
\begin{equation}\label{eq:penalty}
 6-\rho(G)\le \frac{20\pi\sqrt3}{n\ell}
      -\frac{2\pi\sqrt3\log(R/s)}{n\ell^2}+\frac{C}{n\ell^2}.
\end{equation}
\end{proposition}
\begin{proof}
It suffices to consider $\rho(G)<6$. Take $R=\sqrt n$ in
Lemma~\ref{lem:discrete}. Since $\mathbf{x}$ vanishes on $S$, we have
$\Q(\mathbf{x})=\E(\mathbf{x})$. As $R^2=n$, \eqref{eq:discreteenergy} gives
$\|\mathbf{x}\|_2^2\ge n(1-C/\ell)>0$ for large $n$. By
Lemma~\ref{lem:front} and \eqref{eq:form},
\[
 6-\rho(G)\le\frac{\sqrt3(20\pi\ell+C)}
                         {n\ell^2(1-C/\ell)} .
\]
Since $\ell=\frac12\log n-\log a$, we have
$\ell^{-1}=2/\log n+O((\log n)^{-2})$, proving \eqref{eq:universal}.
For at most eleven clusters use $18\pi$ in place of $20\pi$.
After a merger by radius $s$, the bound $20\pi\ell+C$ decreases by
\[
 2\pi\int_s^R\frac{t-s}{t^2}\,dt
 =2\pi\bigl(\log(R/s)-1+s/R\bigr).
\]
The terms $-1+s/R$ are bounded. Since $\log(R/s)\le\ell$, replacing
$(1-C/\ell)^{-1}$ by one costs $O(1/(n\ell^2))$ in the resulting
bound on $6-\rho(G)$. This gives \eqref{eq:penalty}.
\end{proof}

\section{The asymptotic formula and stability}\label{sec:construction}

To prove Theorem~\ref{thm:main}, we construct triangulations for which
$6-\rho(G)$ matches the leading term in \eqref{eq:universal} up to an
error of $O(1/[n(\log n)^2])$.

\begin{lemma}\label{lem:construction}
For every sufficiently large $n$ there is a graph $B_n\in\T_n$ with
twelve vertices of degree five and all other vertices of degree six.
Its equilateral surface consists of two convex lattice hexagons of
side lengths $h+O(\sqrt h)$, where $h\asymp\sqrt n$. For some
absolute $\eta>0$ the intrinsic disks of radius $3\eta h$ about
the twelve five-valent vertices are disjoint standard cone disks of
angle $5\pi/3$.
\end{lemma}
\begin{proof}
In unit lattice coordinates with basis angle $\pi/3$, let $P(a,b,c,d)$
be the hexagon
\[
 0\le i\le a,\qquad 0\le j\le b,\qquad c\le i+j\le a+b-d,
\]
for integers $a,b,c,d$ with $0<c,d<\min\{a,b\}$. The two
corner cuts remove equilateral triangles of sides $c,d$. Thus the
perimeter is $2(a+b)-c-d$ and the number of elementary triangles
is $2ab-c^2-d^2$.
Let $h=\lceil\sqrt{(n-2)/6}\rceil$. By Lagrange's four-square theorem
write
\[
 6h^2+2-n=x_1^2+y_1^2+x_2^2+y_2^2
\]
with nonnegative integers $x_i,y_i$. The left side is less than $12h$,
so $x_i+y_i<h$ for large $h$. The hexagons
\[
 P_i=P(2h+x_i,2h-x_i,h+y_i,h-y_i),\qquad i=1,2,
\]
each have perimeter $6h$. The number of elementary triangles in
$P_i$ is $6h^2-2(x_i^2+y_i^2)$, giving $2n-4$ in total.
The six side lengths of $P(a,b,c,d)$ are $c,d,a-c,b-c,a-d,b-d$.
For the chosen parameters these are $h+O(\sqrt h)$, since each
$x_i,y_i$ is $O(\sqrt h)$ by the sum-of-squares identity.
Measuring boundary
arclength from a corner on each polygon, identify the boundaries by
$t\mapsto\lfloor h/2\rfloor-t$ modulo $6h$. The corner positions
before gluing are $jh+O(\sqrt h)$, $0\le j<6$, on each boundary.
Hence the twelve corners alternate along the seam, with consecutive
gaps $h/2+O(\sqrt h)$.

There is no lattice edge between nonconsecutive boundary vertices.
Indeed, vertices at positive integer distances $s,t$ from a common
corner on adjacent sides have squared distance $s^2+st+t^2\ge3$.
Nonadjacent sides are at distance $\Omega(h)$, since after division
by $h$ both polygons converge to a regular hexagon of side one.
On one side only consecutive lattice points can be adjacent.
The boundary map pairs unit edges and is one-to-one, so a repeated
edge could arise only from a chord of the boundary. Thus we obtain a
simple triangulation of the sphere with $n$ vertices by Euler's formula. At a corner the two sectors
have angles $2\pi/3$ and $\pi$, giving degree five. All other vertices
have degree six.

After rescaling, the marked positions on each polygon converge to
the corners and side midpoints of the regular hexagon. Thus for a
small fixed $\eta>0$ the sectors of radius $3\eta h$ there are
disjoint and avoid every nonincident side. Gluing corresponding
sectors gives the required intrinsic disks, since a path leaving
one must first reach its outer arc.
\end{proof}

We give a variance estimate that will also be used in Section~\ref{sec:order}.
A lattice square of side $l$ is the graph of all lattice edges on
$0\le i,j\le l$ in the coordinates above. Its Euclidean shape is a
rhombus. A lattice triangle is the
part with $i+j\le l$. A five-sector disk of radius $l$ consists of
five such triangles joined cyclically along their radial sides.
Balls in the next lemma are graph balls.

\begin{lemma}\label{lem:gridvariance}
Let $h>0$ and let $K$ be a connected graph on at most $C_0h^2$ vertices. Suppose
that for every vertex $v$ the ball of radius $c_0h$ about $v$ is
contained in a lattice square or a five-sector disk embedded in $K$,
of side or radius between $c_0h$ and $C_0h$. For any vector $\mathbf{x}$ on $V(K)$ with mean
$\bar x=|V(K)|^{-1}\sum_v x_v$, we have
\[
 \sum_v(x_v-\bar x)^2\le Ch^2\E_K(\mathbf{x}),\qquad
 \E_K(\mathbf{x})=\sum_{uv\in E(K)}(x_u-x_v)^2,
\]
where $C$ depends only on $c_0,C_0$.
\end{lemma}
\begin{proof}
For a square of side $l$, join each ordered pair of vertices by
changing the first coordinate and then the second. Every path has
length at most $2l$, and each edge occurs on at most $(l+1)^3$ paths,
since a horizontal or vertical step fixes the starting row or
the final column, respectively. No other edges are used. Thus
Cauchy--Schwarz gives
\[
 \sum_v(x_v-\bar x)^2
 =\frac{1}{2(l+1)^2}\sum_{u,v}(x_u-x_v)^2
 \le l(l+1)\E_K(\mathbf{x}).
\]

Suppose a bounded number of patches cover the vertices of $K$ and
each satisfies the estimate. Then so does $K$ if the patches can
be linked by overlaps of at least $ch^2$ vertices. Indeed, for patch means
$m_i,m_j$, averaging
\[
 |m_i-m_j|^2\le2|x_v-m_i|^2+2|x_v-m_j|^2
\]
over an overlap bounds the left side by $C\E_K(\mathbf{x})$. Along a chain
of bounded length the same bound follows by Cauchy--Schwarz.
Writing $K_i$ for the patches, we now have
\[
 \begin{aligned}
 \sum_v(x_v-\bar x)^2&\le \sum_v(x_v-m_1)^2\\
 &\le 2\sum_i\left(\sum_{v\in K_i}(x_v-m_i)^2
          +|V(K_i)|(m_i-m_1)^2\right)\\
 &\le Ch^2\E_K(\mathbf{x}).
 \end{aligned}
\]
In a five-sector disk two consecutive triangles unfold to a lattice
square, with their common side as its short diagonal. The five such
squares form a cycle in which consecutive squares share a triangle of
$(l+1)(l+2)/2$ vertices. Applying the overlap argument with $h=l$
proves the disk estimate.

For the general case take $r=\lfloor c_0h/5\rfloor$ and assume $h$
large. For bounded $h$ one can join all pairs by paths of bounded
length in $K$. Every ball of radius $r-1$ contains $\Omega(h^2)$
vertices. Indeed, its centre lies in a lattice square of side at
least $c_0h$, also when the original patch is a five-sector disk.
In each coordinate choose the sign pointing to the more distant side.
Taking between zero and $\lfloor(r-1)/2\rfloor$ steps in each chosen
direction gives at least $(\lfloor(r-1)/2\rfloor+1)^2$ vertices of
the ball. A maximal set of centres at pairwise
distances greater than $2r$ thus has bounded size, since their
$r$-balls are disjoint. Their $2r$-balls cover $K$. Joining centres
at distance at most $4r+1$ gives a connected graph, by following
paths in $K$ and assigning to each vertex a centre within $2r$.
The patches at adjacent centres contain their respective
$5r$-balls. 
Since the centres are at distance at most $4r+1$, each
patch contains the $(r-1)$-ball about either centre. Thus the overlap
has at least a constant times $h^2$ vertices.
The overlap argument proves the claim.
\end{proof}

\begin{lemma}\label{lem:poincare}
On $B_n$, with $\bar x=n^{-1}\sum_v x_v$, we have
$\|\mathbf{x}-\bar x\one\|_2^2\le Ch^2\E(\mathbf{x})$.
\end{lemma}
\begin{proof}
We check the hypotheses of Lemma~\ref{lem:gridvariance} for $B_n$ at scale $h$. A vertex at
intrinsic distance at most $\eta h$ from a corner lies in the
five-sector disk of graph radius $\lfloor2\eta h\rfloor$ about it.
Each of the five triangles has altitude
$(\sqrt3/2)\lfloor2\eta h\rfloor>3\eta h/2$ for large $h$.
Thus the patch contains the intrinsic disk of radius $3\eta h/2$
about the corner, and hence a graph ball of radius $\eta h/2$ about
the vertex.

Every other vertex has an embedded flat disk of radius
$b=\eta h/20$. This is clear at distance at least $2b$ from the
seam. Otherwise a nearest seam point is at distance at least $18b$
from every corner. In each polygon the half-disk of radius $4b$
there avoids the adjacent sides because the angles are $2\pi/3$,
and avoids the nonadjacent sides by decreasing $\eta$ if necessary.
The two half-disks unfold to a flat disk containing the desired
one. Inscribe a lattice square centred at the vertex, of side
$2\lfloor b/3\rfloor$. Its points are at distance at most $2b/3$
from the centre. Every path of at most $b/5$ steps from the centre
stays in the flat disk and changes each coordinate by at most $b/5$.
Thus its vertices lie in the square, as required.
\end{proof}

We next give one lattice estimate for the asymptotic formula and the
disk comparison in Proposition~\ref{prop:response}. Let $\mathcal C$ be
the infinite triangulation formed by joining five $60^\circ$ sectors
of the triangular lattice cyclically along their radial sides.
Write $o$ for its apex, $D_R$ for the closed disk of graph radius $R$
about $o$, and $\Gamma_R$ for its boundary cycle. In a sector the graph
distance from $o$ to $(i,j)$ is $i+j$, since this sum changes by at
most one along every edge and a path of this length exists.
For a function on the vertices we write $\mathbf{f}$ for the vector
of its values and $f(v)=f_v$ for its entry at $v$. Let $L$ denote the
graph Laplacian, so
$(L\mathbf{f})_v=\sum_{w\sim v}(f(v)-f(w))$. Put
\[
 \theta=5\pi/3,\qquad \alpha=\frac{1}{\sqrt3\,\theta}
              =\frac{\sqrt3}{5\pi},\qquad
 H_R=\sum_{j=1}^R\frac{1}{2j-1}.
\]

\begin{lemma}\label{lem:potential}
There is a nonnegative function $\mathbf{P}$ on $\mathcal C$ with
$P(o)=0$ and $L\mathbf{P}=-\mathbf{e}_o$. Uniformly for $v\in \Gamma_R$, $R\ge1$, we have
\begin{equation}\label{eq:profile}
 P(v)=\alpha\log R+O(1),\qquad
 |P(v)-P(w)|\le C/R\quad(w\sim v),\qquad
 \max_{v\in D_R}P(v)\le 2\alpha H_R .
\end{equation}
\end{lemma}
\begin{proof}
On the triangular lattice with edge directions
$\pm(1,0),\pm(0,1),\pm(1,-1)$ put
\[
 a(i,j)=\frac{3}{4\pi^2}\int_{-\pi}^{\pi}\int_{-\pi}^{\pi}
 \frac{1-\cos(it+ju)}{3-\cos t-\cos u-\cos(t-u)}\,du\,dt .
\]
The integrand is nonnegative and bounded for fixed $(i,j)$, since
the denominator is comparable to $t^2+u^2$ near the origin.
The six-neighbour average of $\cos(it+ju)$ is
$\cos(it+ju)(\cos t+\cos u+\cos(t-u))/3$. With $A$ now denoting
the lattice adjacency operator, cancellation gives
\[
 ((A/6-I)\mathbf{a})(i,j)=\frac{1}{4\pi^2}\int_{-\pi}^{\pi}\int_{-\pi}^{\pi}
             \cos(it+ju)\,du\,dt=\mathbf1_{\{(i,j)=(0,0)\}}.
\]
Every lattice symmetry fixing the origin permutes the six steps.
Its transpose induces a measure-preserving change of variables on
the two-dimensional torus, leaving the denominator invariant. Thus
$\mathbf{a}$ has these symmetries. Since $a(0)=0$, the equation at zero gives
$a(\mathbf{e})=1$ for each unit step $\mathbf{e}$. Copy the values $P(v)=a(v)/5$ from one sector to all
five. Reflection in a radial side shows that, at each nonapical vertex
on that side, the six neighbouring values are those of the full lattice
divided by five. Hence $(L\mathbf{P})_v=0$ off $o$, and the five neighbours of $o$
each have value $1/5$, giving $L\mathbf{P}=-\mathbf{e}_o$.

For $0<t\le\pi$ set
\[
 D(t)=\sqrt{(1-\cos t)(7-\cos t)},\qquad
 b(t)=\frac{2\cos(t/2)}{3-\cos t+D(t)} .
\]
Since $D(t)^2=(3-\cos t)^2-4\cos^2(t/2)$, we have $0\le b(t)<1$.
Writing $b=b(t)$ and summing two geometric series gives
\[
 \frac{D(t)}{3-\cos t-2\cos(t/2)\cos u}
 =\frac{1-b^2}{1-2b\cos u+b^2}
 =1+2\sum_{l\ge1} b^l\cos(lu).
\]
Put $u=v+t/2$ in the inner integral, using periodicity. The denominator
becomes $3-\cos t-2\cos(t/2)\cos v$, while the phase becomes
$(i+j/2)t+jv$. Orthogonality in $v$ for each fixed $t>0$ and
evenness of the inner integral in $t$ give, for $i,j\ge0$,
\begin{equation}\label{eq:potential1d}
 a(i,j)=\frac3\pi\int_0^\pi
       \frac{1-b(t)^j\cos((i+j/2)t)}{D(t)}\,dt .
\end{equation}
As $t\downarrow0$ we have $D(t)=\sqrt3\,t+O(t^3)$ and
$1-b(t)=(\sqrt3/2)t+O(t^2)$. Thus $D(t)\asymp t$ and
$0\le b(t)\le e^{-ct}$ on $(0,\pi]$. By symmetry we may take
$j\ge R/2$, where $R=i+j$. On $(0,1/R)$ use
$1-b(t)^j\le j(1-b(t))$ and $1-\cos((i+j/2)t)\le (Rt)^2/2$.
The numerator is $O(Rt)$, so this part of the integral is $O(1)$.
On $[1/R,\pi]$ the cosine term contributes
$O(\int_{1/R}^{\pi}e^{-cRt/2}\,dt/t)=O(1)$.
Since $1/D(t)=1/(\sqrt3\,t)+O(t)$ near zero, the remaining term
gives $a(i,j)=(\sqrt3/\pi)\log R+O(1)$.
For the difference estimate, first take a sector containing the edge,
then order the coordinates so that $j\ge R/2$ at the first endpoint.
Use the same order at both ends. The difference of the
numerators is $O(t b(t)^{j-1})$, since the exponents differ by at
most one and the phases by at most $t$. Its integral after division
by $D(t)$ is bounded by $C\int_0^\pi e^{-cRt/4}\,dt=O(1/R)$ for
$R\ge4$, as $j-1\ge R/4$. Increasing $C$ covers the smaller layers.
Dividing by five gives the first two estimates.

For the last estimate take $\mathbf{e}=(1,-1)$ and
$d(w)=a(w)-a(w-\mathbf{e})$ on the full lattice. The reflection
$(i,j)\mapsto(j+1,i-1)$ interchanges $0$ and $\mathbf{e}$, so $\mathbf{d}$ is
antisymmetric about the line $i-j=1$. We have $d(w)\to0$ at
infinity by the difference estimate and lattice symmetry, and
$((A/6-I)\mathbf{d})(w)=\mathbf1_{\{w=0\}}-\mathbf1_{\{w=\mathbf{e}\}}$. Thus on
$i-j\ge2$ the value of $d(w)$ is at least its neighbour average.
A negative infimum on this half-plane would be attained.
Choose a minimizer with $i-j$ least. Neighbours on $i-j=1$
have value zero. At $i-j=2$ the only step across this line goes
to the reflected point, of positive value. If $i-j>2$, the neighbour
$(i-1,j)$ is still in the half-plane and has strictly larger value
by our choice. Both cases contradict the averaging inequality. Thus $d(w)\ge0$
on $i-j\ge2$. Moving from $(R,0)$ towards the midpoint of the
layer, then using symmetry, gives $a(i,j)\le a(R,0)$.
Since $D(t)\ge2\sqrt3\sin(t/2)$, \eqref{eq:potential1d} gives
\[
 a(R,0)\le\frac{\sqrt3}{2\pi}\int_0^\pi
        \frac{1-\cos(Rt)}{\sin(t/2)}\,dt
      =\frac{2\sqrt3}{\pi}H_R .
\]
The equality follows by writing the integrand as
$2\sum_{j=1}^R\sin((j-\tfrac12)t)$. Divide by five and use the
monotonicity of $H_R$.
\end{proof}

\begin{proposition}\label{prop:constructiongap}
Let $G\in\T_n$ have twelve five-valent vertices and all other
vertices of degree six. Suppose it satisfies
the patch hypothesis of Lemma~\ref{lem:gridvariance} with $h=\sqrt n$
and contains disjoint copies of $D_{\lfloor c\sqrt n\rfloor}$
centred at the five-valent vertices, with full interior stars.
For its positive unit Perron vector $\mathbf{x}$, uniformly for fixed patch
constants and $c>0$,
\begin{align}
 x_p&=\frac{2\sqrt3\,\theta}{\sqrt n\log n}
       \left(1+O((\log n)^{-1})\right)
       &&(p\in S),\label{eq:apex}\\
 6-\rho(G)&=\frac{40\pi\sqrt3}{n\log n}
       +O\!\left(\frac{1}{n(\log n)^2}\right).
       \label{eq:matching-gap}
\end{align}
\end{proposition}
\begin{proof}
Choose $R=\lfloor c\sqrt n/4\rfloor$. In the disk about $p\in S$,
write $|v-p|$ for the Euclidean distance from $v$ to the apex $p$
in a sector containing $v$. Take a fixed twice continuously
differentiable function $\chi$ equal to one on $[0,1]$ and zero on
$[2,\infty)$. Define the vector $\vphi_p$ by
\[
 \phi_p(v)=\chi(|v-p|/R)\bigl(\alpha\log R-P(v)\bigr)
\]
in this disk and by zero elsewhere. The support and its neighbours
lie inside the disk since $\sqrt3\,j/2\le |v-p|\le j$ on $\Gamma_j$.
We claim
\begin{equation}\label{eq:cutoffpot}
 L\vphi_p=\mathbf{e}_p-\vmu_p,\qquad
 \one^{\mathsf T}\vmu_p=1,\qquad
 \|\vmu_p\|_\infty=O(1/n),\qquad \|\vphi_p\|_2=O(\sqrt n).
\end{equation}
Indeed, apart from the unit source, the Laplacian is supported on
$R-1\le |v-p|\le 2R+1$. On this annulus, put
$g(v)=\chi(|v-p|/R)$ and $f(v)=\alpha\log R-P(v)$.
By Lemma~\ref{lem:potential}, $\mathbf{f}$ is bounded and harmonic,
with edge differences $O(1/R)$. In flat coordinates the gradient and
Hessian of the smooth cutoff have norms $O(1/R)$ and $O(1/R^2)$,
respectively. Pairing opposite unit steps cancels the linear terms, so
$(L\mathbf{g})_v=O(1/R^2)$. The identity
\[
 (L\vphi_p)_v=g(v)(L\mathbf{f})_v+f(v)(L\mathbf{g})_v
     -\sum_{w\sim v}(g(v)-g(w))(f(v)-f(w))
\]
gives $\|\vmu_p\|_\infty=O(1/R^2)=O(1/n)$.
Its total mass follows from $\one^{\mathsf T}L=\mathbf{0}^{\mathsf T}$.
No sign condition on
$\vmu_p$ is needed. The annulus contains no cone point, so the
opposite-step cancellation applies there in the flat lattice coordinates.
For $j\ge1$ layer $\Gamma_j$ has $5j$ vertices and
$|\phi_p(v)|\le C(1+|\log(j/R)|)$ there. On the support $j\le3R$,
and the layers with $2^{-k-1}R<j\le2^{-k}R$ contribute at most
$C4^{-k}R^2(1+k)^2$ to the squared norm for $k\ge0$.
Summing and including the outer layers and $\phi_p(p)=\alpha\log R$
proves \eqref{eq:cutoffpot}.

Normalize the Perron vector $\mathbf{u}$ to have mean one. Since
$6I-A=L+\sum_{p\in S}\mathbf{e}_p\mathbf{e}_p^{\mathsf T}$,
the Perron equation and its sum over the vertices give
\begin{equation}\label{eq:perronidentity}
 L\mathbf{u}=(6-\rho(G))\mathbf{u}-\sum_{p\in S}u_p\mathbf{e}_p,\qquad
 \sum_{p\in S}u_p=n(6-\rho(G))=O(1/\log n),
\end{equation}
where the bound follows from Proposition~\ref{prop:universal}.
Its
hypothesis $\rho(G)<6$ holds because $G$ is connected, has maximum
degree six and has vertices of degree five. 
By positivity each $u_p$ is $O(1/\log n)$. Put
$\mathbf{z}=\mathbf{u}+\sum_{p\in S}u_p\vphi_p$. Then
\[
 L\mathbf{z}=(6-\rho(G))\mathbf{u}-\sum_{p\in S}u_p\vmu_p,\qquad
 \|L\mathbf{z}\|_2\le C\|\mathbf{u}\|_2/(n\log n),
\]
using $\|\vmu_p\|_2\le\sqrt n\|\vmu_p\|_\infty=O(n^{-1/2})$
and $\|\mathbf{u}\|_2\ge\sqrt n$. Subtract the mean $\bar z$ of the
entries of $\mathbf{z}$ and put $\mathbf{z}_0=\mathbf{z}-\bar z\one$.
By Lemma~\ref{lem:gridvariance} and Cauchy--Schwarz,
\[
 \|\mathbf{z}_0\|_2^2\le Cn\,\E(\mathbf{z})
 =Cn\,\mathbf{z}_0^{\mathsf T}L\mathbf{z}
 \le Cn\|\mathbf{z}_0\|_2\|L\mathbf{z}\|_2.
\]
If $\mathbf{z}_0=\mathbf{0}$ the next bound is immediate. Otherwise
divide by $\|\mathbf{z}_0\|_2$ and use the estimate on $L\mathbf{z}$.
This yields $\|\mathbf{z}_0\|_2\le C\|\mathbf{u}\|_2/\log n$, while
\eqref{eq:cutoffpot} gives
$\|\mathbf{z}-\mathbf{u}\|_2=O(\sqrt n/\log n)$.
Projecting onto the orthogonal complement of $\one$, we obtain
\[
 \|\mathbf{u}-\one\|_2\le\|\mathbf{z}_0\|_2
 +\|\mathbf{z}-\mathbf{u}\|_2\le C\|\mathbf{u}\|_2/\log n.
\]
Since $\|\mathbf{u}\|_2^2=n+\|\mathbf{u}-\one\|_2^2$, the preceding
bound gives $n\le\|\mathbf{u}\|_2^2\le n+
C\|\mathbf{u}\|_2^2/(\log n)^2$. Dividing by
$1-C/(\log n)^2$ and taking square roots gives
$\|\mathbf{u}\|_2=\sqrt n(1+O((\log n)^{-2}))$.

Finally evaluate
$\mathbf{u}^{\mathsf T}L\vphi_p=\vphi_p^{\mathsf T}L\mathbf{u}$
using \eqref{eq:cutoffpot} and \eqref{eq:perronidentity}. The supports
are disjoint, so $\vphi_p$ vanishes at all other defects. Thus
\[
 (1+\alpha\log R)u_p
 =\vmu_p^{\mathsf T}\mathbf{u}+(6-\rho(G))\vphi_p^{\mathsf T}\mathbf{u}
 =1+O(1/\log n).
\]
For the last equality we used $\one^{\mathsf T}\vmu_p=1$ and the bounds
\[
 \begin{aligned}
 |\vmu_p^{\mathsf T}\mathbf{u}-1|
 &\le\|\vmu_p\|_2\|\mathbf{u}-\one\|_2=O(1/\log n),\\
 (6-\rho(G))\,|\vphi_p^{\mathsf T}\mathbf{u}|
 &\le (6-\rho(G))\|\vphi_p\|_2\|\mathbf{u}\|_2=O(1/\log n).
 \end{aligned}
\]

As $\log R=\tfrac12\log n+O(1)$, we get
$u_p=2/(\alpha\log n)+O((\log n)^{-2})$.
Dividing by $\|\mathbf{u}\|_2$ gives \eqref{eq:apex}, and summing over
the twelve defects in \eqref{eq:perronidentity} gives
\eqref{eq:matching-gap}, since $24/\alpha=40\pi\sqrt3$.
\end{proof}

\begin{proof}[Proof of Theorem~\ref{thm:main}]
The graphs $B_n$ from Lemma~\ref{lem:construction} satisfy the
hypotheses of Proposition~\ref{prop:constructiongap} by the proof
of Lemma~\ref{lem:poincare}, since $h\asymp\sqrt n$.
They have
$\Delta(B_n)=6$ and are connected and nonregular. Thus $\rho(B_n)<6$:
equality in the maximum-degree bound would force the positive Perron
vector to have its maximum at every vertex, and then every degree to be six.
The result follows from \eqref{eq:matching-gap}
and Proposition~\ref{prop:universal}, since
$6-\rho(n)=\max_{G\in\T_n}(6-\rho(G))$.
\end{proof}

We turn to Theorem~\ref{thm:stability}. The sharper estimate
\eqref{eq:penalty} in Proposition~\ref{prop:universal} will allow us to
separate the clusters before determining their possible degree multisets.
Suppose $G\in\T_n$ satisfies \eqref{eq:near} for a fixed $K>0$ and sufficiently large $n$. Then $\rho(G)<6$. Let $S_1,\ldots,S_k$ be the clusters from Lemma~\ref{lem:cores}.

\begin{lemma}\label{lem:separation}
There are twelve clusters, each of total degree deficit one. Distinct clusters are at graph distance at least $c(K)\sqrt n$.
\end{lemma}
\begin{proof}
If $k\le11$, Proposition~\ref{prop:universal} gives $6-\rho(G)\le36\pi\sqrt3/(n\log n)+O(n^{-1}(\log n)^{-2})$, contradicting \eqref{eq:near} for large $n$. Thus $k=12$. By Lemma~\ref{lem:cores} their positive integer deficits sum to twelve, so each equals one.

Fix two clusters and let $d$ be their minimum intrinsic distance.
With $a,R,\ell$ from Proposition~\ref{prop:universal}, put
$s=\max\{a,d/2+1\}$. The midpoint of a shortest path joining the two
clusters belongs to both open $s$-neighbourhoods. Each cluster already
lies in one component of $U(s)$, so \eqref{eq:penalty} applies if
$s\le R$. Combining it with \eqref{eq:near} and multiplying by
$n\ell^2$ gives
\[
 2\pi\sqrt3\log(R/s)
 \le 20\pi\sqrt3\,\ell\left(1-\frac{2\ell}{\log n}\right)
     +K\frac{\ell^2}{(\log n)^2}+C.
\]
Since $\ell=\frac12\log n-\log a$, the factor in parentheses equals
$2\log a/\log n$. Thus $\log(R/s)\le C(K)$, a bound also valid for
$s>R$. It follows that $s\ge c(K)R>a$ for large $n$, so
$d=2(s-1)\ge c'(K)\sqrt n$. The graph distance is at least $d$
by \eqref{eq:metric}.
\end{proof}

\begin{lemma}\label{lem:degreeclass}
The degree multiset of each cluster is one of those in \eqref{eq:types}.
\end{lemma}
\begin{proof}
For a fixed cluster $S_i$, define $\mathbf{b}$ by setting $b_v=\kap(v)$ on $S_i$ and $b_v=0$
elsewhere. Write $s=\sum_v b_v^2$ and $t=\sum_v b_v^3$. Since
$b_v^2\equiv b_v\pmod2$ and $\sum_v b_v=1$, the integer $s$ is odd.
Take the cutoff $\mathbf{y}$ of Lemma~\ref{lem:cores} about $S_i$ with radius
$c(K)\sqrt n/3$, using the separation constant of
Lemma~\ref{lem:separation}. It vanishes on all other clusters and is
one on $S_i$ and its neighbours. Thus $((6I-A)\mathbf{y})_v=\kap(v)$ on $S_i$.
By \eqref{eq:form} and \eqref{eq:cutoffenergy},
\[
 \mathbf{b}^{\mathsf T}(6I-A)\mathbf{y}=s,\qquad
 \Q(\mathbf{y})=1+\E(\mathbf{y}),\qquad
 0\le\Q(s\mathbf{y}-\mathbf{b})=\Q(\mathbf{b})-s^2+s^2\E(\mathbf{y}).
\]
By Lemma~\ref{lem:bounded}, $s\le142$, so
$s^2\E(\mathbf{y})=O(1/\log n)<1$ for sufficiently large $n$. Since both
$\Q(\mathbf{b})$ and $s^2$ are integers, this gives $s^2\le\Q(\mathbf{b})$.

Now sum over all triangular faces. Each vertex $v$ occurs on $d(v)$
faces and each edge on two. As $d(v)b_v^2=6b_v^2-b_v^3$, we have
\[
 0\le\sum_f\Big(\sum_{v\in f}b_v\Big)^2
   =6s-t+4\sum_{uv\in E(G)}b_ub_v
   =6s-t+2\mathbf{b}^{\mathsf T}A\mathbf{b} .
\]
Since $|t|\le s\max_v |b_v|\le s^{3/2}$, we obtain
\[
 s^2\le\Q(\mathbf{b})=6s-\mathbf{b}^{\mathsf T}A\mathbf{b}\le9s-t/2\le9s+s^{3/2}/2.
\]
Thus $s-\sqrt s/2\le9$. The left side is increasing for $s\ge1$
and exceeds nine at $s=11$, so the odd integer $s$ is at most nine.

Suppose $s=9$. Then $s^2\le9s-t/2$ gives $t\le0$. An entry of
absolute value three would exhaust the squared norm and leave the sum
different from one. Thus all entries are in $\{0,\pm1,\pm2\}$.
If $n_j$ counts the entries equal to $j$, then
$t=1+\sum_v(b_v^3-b_v)=1+6(n_2-n_{-2})$, so $n_{-2}>n_2$.
Two entries equal to $-2$ would leave only one unit of squared norm,
too little to bring the sum to one. Consequently $n_{-2}=1$ and
$n_2=0$. The five remaining nonzero entries sum to three and hence are
$-1,1,1,1,1$. Only edges joining opposite signs can contribute
negatively to $\sum_{uv\in E(G)}b_ub_v$. Even if all such pairs are
edges, their contribution is $-(2+1)\cdot4=-12$. Therefore
$\Q(\mathbf{b})\le54+24<81$, a contradiction.

Hence $s\le7$. If all nonzero entries have absolute value one, there
are $j$ negative entries and $j+1$ positive ones for $0\le j\le3$.
Otherwise there is exactly one entry of absolute value two, and at
most three unit entries remain. For $2$ their sum must be $-1$, giving
either $-1$ or $1,-1,-1$. For $-2$ their sum must be three, giving
$1,1,1$. Converting deficits back to degrees gives \eqref{eq:types}.
\end{proof}

\begin{proof}[Proof of Theorem~\ref{thm:stability}]
Lemma~\ref{lem:cores} bounds the cluster diameters, and Lemmas~\ref{lem:separation} and~\ref{lem:degreeclass} give \eqref{eq:sep} and \eqref{eq:types}. Each listed multiset contributes at most seven to $\sum_v\kap(v)^2$ and contains at most one vertex of degree four or eight. The remaining assertions follow by summing over the twelve clusters.
\end{proof}

\begin{corollary}\label{cor:weak}
Suppose $G_n\in\T_n$ and $n\log n\,(6-\rho(G_n))\to40\pi\sqrt3$. For all sufficiently large $n$, the defect set splits into twelve clusters of bounded diameter and total deficit one, each with a degree multiset in \eqref{eq:types}. Distinct clusters are at graph distance at least $n^{1/2-o(1)}$.
\end{corollary}
\begin{proof}
The leading constant again excludes $k\le11$ by
Proposition~\ref{prop:universal}. Thus there are twelve clusters and
each has deficit one. With $d,s,R,\ell$ as in the proof of
Lemma~\ref{lem:separation}, write
$n\log n\,(6-\rho(G_n))=40\pi\sqrt3+e_n$, where $e_n\to0$. For $s\le R$
the same calculation gives
\[
 2\pi\sqrt3\log(R/s)
 \le O(1)+|e_n|\frac{\ell^2}{\log n}=o(\log n).
\]
Thus $s\ge R\exp(-o(\log n))=n^{1/2-o(1)}$, which also holds if
$s>R$. As $d=2(s-1)$ for large $n$, the same lower bound holds for
the graph distance. If $D_n$ is the minimum graph distance between
clusters, then $\log(D_n/3)\ge(1/2-o(1))\log n$. The cutoff of radius
$D_n/3$ therefore has energy $O(1/\log n)$ by \eqref{eq:cutoffenergy}.
This was the only use of the stronger separation in the proof of
Lemma~\ref{lem:degreeclass}, so the same list follows.
\end{proof}

\section{Defect clusters and the five-sector cone}\label{sec:cone}

We use the five-sector cone $\mathcal C$ and its disks $D_R$ from
Section~\ref{sec:construction}. We will compare an isolated cluster
with the apex of $\mathcal C$ while keeping a common boundary.

Consider a sequence of oriented spherical triangulations of increasing
order and uniformly bounded maximum degree. In each triangulation mark
the vertices of a defect cluster of bounded diameter and total deficit
one, at distance tending to infinity from all other defects. Root the
triangulation at a marked vertex. For each fixed graph radius there are
only finitely many possible rooted neighbourhoods, including faces,
orientations and marks. Passing to a diagonal subsequence and identifying
successive neighbourhoods by rooted isomorphisms gives a locally finite
rooted triangulation $X$. Each fixed rooted neighbourhood in $X$ occurs
in all sufficiently late members of the subsequence. We can do this
simultaneously for the twelve clusters in Theorem~\ref{thm:stability}.

Write $S$ for the marked vertices in $X$, $k=|S|$ and
$D=\diam_X(S)$, using graph distance. The bounded cluster diameter
ensures that all marks are retained. Separation from the remaining
defects implies that $S$ is precisely the defect set of $X$. We use
$d_X(v)$ for vertex degrees and $d_M$ for the intrinsic metric on the
equilateral surface of $X$.

\begin{lemma}\label{lem:coneend}
The surface $X$ is homeomorphic to the plane. If $k=1$, then $X$ is
isomorphic to $\mathcal C$ as a triangulated surface. If $k\ge2$ and
$b\ge0$, set $R=\lceil 2(k-1)D+b\rceil+2$. There is a triangulated disk
$P_R$ in $X$ containing the graph $b$-neighbourhood of $S$ in its
interior. Its boundary and exterior are isomorphic to those of $D_R$
in $\mathcal C$, and the isomorphism extends one layer inside the
boundary. The disk and any fixed number of outer layers occur in all
sufficiently late members of the subsequence.
\end{lemma}

\begin{proof}
The full star of every vertex is a disk, as we see by taking a rooted
neighbourhood containing all incident faces. Thus $X$ is an orientable
surface without boundary. It is infinite, since a finite limit with all
its vertex stars would already be a whole connected member of the sequence.
The proof of \eqref{eq:metric} applies to $X$. Each face meeting an
intrinsic ball of radius $r$ about a vertex has all its vertices within
graph distance $2(r+1)$ of that vertex. This graph ball is finite, so
every closed intrinsic ball is compact. In particular shortest paths
exist, by taking a uniformly convergent subsequence of constant-speed
paths whose lengths approach the distance.

Let $U_X(t)$ be the open intrinsic $t$-neighbourhood of $S$ and
$L_X(t)$ its boundary length. The argument of Lemma~\ref{lem:front}
applies on each bounded interval $0<t\le T$. Indeed, the closed
$(T+1)$-neighbourhood meets only finitely many triangles. All points
in them are within distance $T+2$ of $S$, so the possible developed
source images in each face form a finite set. The angle defects sum
to $\pi/3$, which gives at regular radii
\[
 L_X'(t)\le2\pi\chi(U_X(t))-\pi/3.
\]
For all sufficiently large regular $t$, the closure of $U_X(t)$ is
connected, since each component contains a mark and the marks can be
joined by fixed paths. It is a compact orientable surface with nonempty
boundary, since $X$ is noncompact. Its Euler characteristic agrees
with that of its interior. If this characteristic were nonpositive
at all sufficiently large regular radii, we would have $L_X'(t)\le
-\pi/3$ there. By continuity and the finiteness of exceptional radii
on each bounded interval this would eventually make $L_X$ negative.
Thus arbitrarily large regular radii have positive Euler characteristic.
For a connected compact orientable surface of genus $g$ with $a\ge1$
boundary components, $2-2g-a>0$ forces $g=0$ and $a=1$.
Hence we can exhaust $X$ by closed disks, each in the interior of the
next. The region between consecutive boundaries is an annulus. Mapping
these disks successively onto concentric closed disks of radii
$1,2,\ldots$, extending across each annulus, gives a homeomorphism
from $X$ to the plane.

Suppose $k\ge2$. In a shortest-path tree rooted at a vertex of $S$,
let $T$ be the union of the paths from the root to the other marks.
Its length $\ell$ is at most $(k-1)D$. Cutting the plane along $T$
gives a surface homeomorphic to $S^1\times[0,\infty)$. Indeed, a
small closed regular neighbourhood of the embedded tree is a disk,
as can be seen by adding one leaf edge at a time. Cutting this
neighbourhood along the tree gives a collar whose inner boundary
runs twice along each edge. Thus the cut surface has one boundary of
length $2\ell$, containing every copy of each cone point.

Unfold the unit triangles on the universal cover of the flat interior,
extending each development to the adjacent boundary sectors. One
circuit around the boundary changes the developed coordinate by
\[
 z\longmapsto uz+w,\qquad u=e^{\pm i\pi/3},\qquad
 w\in\mathbb Z[e^{i\pi/3}].
\]
Indeed, a loop enclosing $T$ is a product of loops about the individual
marks, transported to a common base point. Their rotation angles add
up to the total angle defect, up to orientation, and unfolding preserves
the triangular lattice. Since $1-u$ is a unit of this ring, the fixed
point $o=w/(1-u)$ is a lattice vertex.

Let $N$ be the norm whose unit ball is the convex hull of the six
unit lattice directions. Both $r=|z-o|$ and $q=N(z-o)$ are single-valued
on the cut surface, since the coordinate changes are powers of the
rotation about $o$. The inscribed and circumscribed circles of the
unit hexagon give $r\le q\le 2r/\sqrt3$. Develop the boundary circuit
starting at any boundary point $z$. Its displacement is $(u-1)(z-o)$
and its $N$-length is $2\ell$. Multiplication by $u-1$ is a lattice
rotation, so $q\le R_*:=2\ell$ at every boundary point, including
each copy of a branch vertex.

For an interior point $x$, a shortest path to $T$ develops to a
straight segment up to its first meeting with $T$. At that meeting
the developed radius is at most $R_*$. Consequently
$d_M(x,T)\le |z-o|+R_*$, where $z$ is the developed image of $x$.
Every closed sublevel set of $r$ is compact,
since it lies over a bounded neighbourhood of the finite tree, cut
along finitely many edges. In particular $r$ is unbounded.

For $r>R_*$ the outward radial unit field is well defined and its
flow increases $r$ at unit speed. Every closed strip
$R_*<r_1\le r\le r_2$ is compact and avoids both the centre and the
cut boundary, so the flow continues in either direction up to the ends
of the strip. For any $r_0>R_*$ it therefore identifies $\{r\ge r_0\}$
with $\{r=r_0\}\times[r_0,\infty)$. The level is a compact
one-manifold without boundary. It is a single circle, since each
circle component would give an unbounded component of the complement
of the compact sublevel $\{r\le r_0\}$, and the half-cylinder has only
one such component.

On the level circle use arclength divided by $r_0$ as the angular
coordinate and carry it along the radial rays. In each development
the rays are straight and the transverse lengths scale by $r/r_0$.
Thus the metric on this end is $dr^2+r^2d\theta^2$, where the period
$\theta_*$ is the length of the level circle divided by $r_0$.
In the uncut plane the circle bounds a disk containing $T$, since
its unbounded side is the product end above. Oriented with this disk
on the left, the circle has curvature $1/r_0$ in every flat chart.
The angle count of Lemma~\ref{lem:front} on the disk gives
$\theta_*+\pi/3=2\pi$. Thus $\theta_*=5\pi/3$. Choose a lattice ray
from $o$ as angular origin. The five successive $60^\circ$ sectors
carry the triangular lattice, and the terminal ray is identified
with the initial one by a lattice rotation about $o$. This identifies
the end with the corresponding part of $\mathcal C$ and preserves the
triangulation.

The identification extends throughout $q>R_*$. Indeed $q/r$ is
constant on each radial ray. The region $R_*<q_0\le q\le q_1$ is
compact and avoids the centre and the cut boundary, by the bounds
on $q$ in terms of $r$. Thus from any point with $q>R_*$ we can follow
its ray out to the identified end and then follow the corresponding
ray back to the same radius on the other surface. Uniqueness of the
flow gives inverse maps. They preserve the triangulation because
they continue the same lattice identifications in flat coordinates.

In a standard sector with coordinates $i,j\ge0$, we have $q=i+j$.
Thus $q=R$ is the mesh cycle $\Gamma_R$ and the entire layer down to
$q=R-1$ is identified, since $R-1>R_*$. This cycle bounds a compact
triangulated disk $P_R$ on the side containing $T$. A graph path of
length at most $b$ from $S$ cannot reach the cycle. After its last
visit to $T$ before a first meeting with the cycle, $q$ starts at
most at $R_*$ and changes by at most one per edge, whereas $R>R_*+b$.
This proves the required containment.

If $k=1$, the sole mark has degree five. Delete it and develop the
punctured plane. The rotation centre is the developed image of the
mark, as seen by taking a circuit in its cone neighbourhood. A shortest
path to the mark develops to a straight segment ending at $o$, so $r$
is the intrinsic distance to the mark. Every closed strip
$0<r_1\le r\le r_2$ is compact in the punctured surface. Starting
with a small standard cone neighbourhood, the same radial flow extends
its lattice identification across every such strip. Completing the
punctured surface gives $\mathcal C$.

Finally, each of the disks and any fixed finite number of outer
layers, together with all incident vertex stars, fit inside a fixed
rooted neighbourhood. This transfers the disks and all edges incident
to their boundary vertices to the original triangulations.
\end{proof}

\begin{lemma}\label{lem:layers}
For a nonempty $U\subseteq S$, write $L_i=\{v:\dist_X(v,U)=i\}$.
If $j\ge0$ is an integer and every defect outside $U$ is at distance
at least $j+1$ from $U$, then
\[
 |E(L_j,L_{j+1})|\le(2j+1)\sum_{s\in U}d_X(s).
\]
\end{lemma}
\begin{proof}
The lattice symmetries preserve the norm $N$ above, so lengths
measured with this norm in each face give a path metric $d_N$ on $X$.
Extend $f(v)=\dist_X(v,U)$ affinely over each face. Its increment in
each unit edge direction has absolute value at most one. Since the
unit ball of $N$ is the convex hull of these directions, $f$ is
$1$-Lipschitz for $d_N$.

Let $m$ be the midpoint of an edge $vw$ with $v\in L_j$ and
$w\in L_{j+1}$. Then $f(m)=j+1/2$. A shortest graph path from $U$
to $v$ followed by half of $vw$ has this $N$-length. Conversely,
$f|_U=0$ gives $d_N(m,U)\ge f(m)$, proving equality.
Among the shortest $N$-paths from $U$ to $m$ choose one of least
Euclidean length. To justify this choice, parametrize a minimizing
sequence by $N$-arclength on the same interval. Since
$d_M\le d_N\le 2d_M/\sqrt3$, the paths are equicontinuous with
images in a common compact set. A uniformly convergent subsequence
has a limit minimizing both lengths in the stated order, by lower
semicontinuity.

Let $x$ be the point at $N$-arclength $t$ from the source $s$ on the
chosen path. Applying the Lipschitz bound for $f$ from both ends gives
\[
 t\ge f(x)\ge f(m)-(j+1/2-t)=t.
\]
For $0<t\le j+1/2$ the path therefore meets neither $U$, where
$f=0$, nor any other defect, where $f\ge j+1$. In a convex flat
chart, replacing a subarc by its chord does not increase $N$-length
and strictly decreases Euclidean length unless the subarc is straight.
Thus the path develops to a straight radial segment of $N$-length
$j+1/2$.

The tangent cone at $s$ consists of $d_X(s)$ lattice sectors.
Unfolding preserves the lattice, so this segment ends at a lattice-edge
midpoint in the cone. We retain the starting sector even if distinct
sectors have overlapping planar developments. Such a midpoint in the
cone determines the initial direction and length, and straight
continuation is unique until another cone point is reached. Choosing
one path per crossing edge therefore maps the edges injectively to
pairs consisting of a source and a midpoint in its tangent cone.

In one sector the midpoints at $N$-radius $j+1/2$ have coordinates
$a+b=j+1/2$ with $a=0,1/2,\ldots,j+1/2$. Indeed, exactly one
coordinate is a half-integer and the other is integral. These points
bisect edges parallel to the coordinate axes. There are $2j+2$ such
points, and each of the two endpoints is shared by two adjacent
sectors. The $d_X(s)$ sectors thus supply $d_X(s)(2j+1)$ midpoints.
Summing over $s\in U$ proves the bound.
\end{proof}

\Needspace{8\baselineskip}

We now compare the minima of two quadratic forms on disks with a common boundary. The following uniqueness result will allow us to pass from one choice of boundary values to all nonnegative boundary values.

\begin{lemma}\label{lem:coneprofile}
The equation $6\mathbf{h}=A(\mathcal C)\mathbf{h}$ has a unique positive
solution with $h(o)=1$. It is $\mathbf{h}=\one+\mathbf{P}$, where
$\mathbf{P}$ is given by Lemma~\ref{lem:potential}.
\end{lemma}
\begin{proof}
Since $L\mathbf{P}=-\mathbf{e}_o$, $P(o)=0$ and
$6I-A(\mathcal C)=L+\mathbf{e}_o\mathbf{e}_o^{\mathsf T}$, the vector
$\mathbf{h}=\one+\mathbf{P}$ satisfies the equation.
Let $\mathbf{u}$ be any positive solution with $u(o)=1$. Put
$c=\inf_v u(v)/h(v)$ and $\mathbf{p}=\mathbf{u}-c\mathbf{h}$. Then
$\mathbf{p}\ge\mathbf{0}$, $6\mathbf{p}=A(\mathcal C)\mathbf{p}$ and
$\inf_v p(v)/h(v)=0$. If $\mathbf{p}$ vanishes anywhere, the equation
and connectivity give $\mathbf{p}=\mathbf{0}$. Suppose that
$\mathbf{p}>\mathbf{0}$.

For an even integer $r\ge4$, let $\veta$ equal one on layers $r,\ldots,2r$, zero at distances at most $r/2$ or at least $3r$ from $o$, and linear in the distance on the two intervening intervals. For $\mathbf{g}\in\{\mathbf{p},\mathbf{h}\}$ we have $(L\mathbf{g})_v=0$ for $v\ne o$. Since $\eta_o=0$, summing by edges gives
\[
 0=\sum_v (L\mathbf{g})_v\frac{\eta_v^2}{g_v}
   =\sum_{vw\in E(\mathcal C)}
     (g_v-g_w)\left(\frac{\eta_v^2}{g_v}-\frac{\eta_w^2}{g_w}\right).
\]
Expanding and rearranging yields
\[
 \sum_{vw\in E(\mathcal C)}
 \left(\eta_v\sqrt{g_w/g_v}-\eta_w\sqrt{g_v/g_w}\right)^2
 =\sum_{vw\in E(\mathcal C)}(\eta_v-\eta_w)^2=O(1),
\]
since the cutoff varies by at most $2/r$ on $O(r^2)$ edges. On the edges of $\Gamma_k$ for $r\le k\le2r$ both cutoff values are one. Use $(\sqrt t-1/\sqrt t)^2\ge(\log t)^2$ for $t>0$, which follows from $|\sinh y|\ge|y|$ with $y=\tfrac12\log t$. The cycles are edge-disjoint, so adding the two estimates and averaging over $k$ gives a common layer $k\in[r,2r]$ with
\[
 \sum_{vw\in E(\Gamma_k)}
 \bigl[(\log p_v-\log p_w)^2+(\log h_v-\log h_w)^2\bigr]\le C/r.
\]
Joining any two vertices along the $5k$-cycle $\Gamma_k$ and applying Cauchy--Schwarz bounds the oscillation of $\log(p_v/h_v)$ there by $\sqrt{10kC/r}=O(1)$. At every vertex, including $o$,
\[
 \frac{p_v}{h_v}
 =\sum_{w\sim v}\frac{h_w}{6h_v}\frac{p_w}{h_w},
 \qquad \sum_{w\sim v}\frac{h_w}{6h_v}=1.
\]
An interior extremum therefore propagates to every neighbour and hence to the boundary. Exponentiating the oscillation bound gives
\[
 \max_{v\in D_k}\frac{p_v}{h_v}=\max_{v\in\Gamma_k}\frac{p_v}{h_v}
 \le C\min_{v\in\Gamma_k}\frac{p_v}{h_v}=C\min_{v\in D_k}\frac{p_v}{h_v}.
\]
Since $k\ge r$ and $\inf_{v\in V(\mathcal C)}p_v/h_v=0$, the right side tends to zero as $r\to\infty$. This contradicts $p(o)>0$. Thus $\mathbf{u}=c\mathbf{h}$, and $u(o)=h(o)=1$ gives $c=1$.
\end{proof}

Let $X,P_R$ be as in Lemma~\ref{lem:coneend}. Identify the exterior of $P_R$ and one inner layer with those of $D_R$. For $s\ge R$, let $P_s$ be the disk in $X$ bounded by the corresponding cycle $\Gamma_s$. For an eventually constant function $\mathbf{f}$ on $X$, put
\[
 Q_X(\mathbf{f})=\sum_{vw\in E(X)}(f(v)-f(w))^2+\sum_{v\in V(X)}\kap(v)f(v)^2 .
\]
Both sums have only finitely many nonzero terms. The deficits use degrees in the whole triangulation. Define $Q_{\mathcal C}$ analogously. For a finite disk $Y$ with boundary vertex set $B$ and interior vertex set $I_Y$, write $A_I=A(Y)[I_Y,I_Y]$ and $A_{IB}=A(Y)[I_Y,B]$. For boundary data $\mathbf{b}$ on $B$ and $t>\rho(A_I)$ define
\[
 m_Y(t,\mathbf{b})=\min_{\mathbf{z}|_B=\mathbf{b}}\mathbf{z}^{\mathsf T}(tI-A(Y))\mathbf{z} .
\]
The terms involving $\mathbf{z}_I=\mathbf{z}|_{I_Y}$ are $\mathbf{z}_I^{\mathsf T}(tI-A_I)\mathbf{z}_I-2\mathbf{z}_I^{\mathsf T}A_{IB}\mathbf{b}$. Since $tI-A_I$ is positive definite, the unique minimizer is given by
\[
 \mathbf{z}_I=(tI-A_I)^{-1}A_{IB}\mathbf{b} .
\]
Thus $m_Y$ is quadratic in $\mathbf{b}$ and jointly continuous in $(t,\mathbf{b})$. For two disks inducing the same graph on $B$, adjoining a common exterior with fixed values leaves the difference of the minima unchanged. Indeed, the extra vertex and edge terms are identical, with the terms on $B$ counted only once.

\begin{proposition}\label{prop:response}
Suppose the graph induced by the interior vertices of each $P_s$, $s\ge R$, has adjacency spectral radius less than $6$. If $f(v)=1$ on and outside $\Gamma_R$ and $qQ_X(\mathbf{f})<1$ for some $q\ge\max_{v\in D_R}h(v)$, then there are an integer $s>R$ and constants $\eta,\varepsilon>0$ such that
\begin{equation}\label{eq:responsepositive}
m_{D_s}(t,\mathbf{b})-m_{P_s}(t,\mathbf{b})\ge\eta\|\mathbf{b}\|_2^2
 \qquad(\mathbf{b}\ge\mathbf{0},\ |t-6|<\varepsilon).
\end{equation}
\end{proposition}

\begin{proof}
First take the boundary values of $\mathbf{h}$. Let
$\vxi=(q\one-\mathbf{h})_+$, taking the positive part entry by entry.
By Lemmas~\ref{lem:potential} and~\ref{lem:coneprofile}, $h(v)$ tends
to infinity uniformly along the layers, so $\vxi$ has finite support
and $\xi_o=q-1$. Choose an integer $\ell>R+1$ with
$\operatorname{supp}\vxi\subseteq D_{\ell-1}$.
The map $a\mapsto(q-a)_+$ is nonincreasing and $1$-Lipschitz.
Since $L\mathbf{h}=-\mathbf{e}_o$, summing by edges gives
\[
 \sum_{vw\in E(\mathcal C)}(\xi_v-\xi_w)^2
 \le-\sum_{vw\in E(\mathcal C)}(h_v-h_w)(\xi_v-\xi_w)
 =-\sum_v\xi_v(L\mathbf{h})_v=q-1.
\]
Thus $Q_{\mathcal C}(\vxi)\le(q-1)+(q-1)^2=q(q-1)$. On $D_\ell$, replacing $\mathbf{h}$ by $\widetilde{\mathbf{h}}=\mathbf{h}+\vxi$ increases the form of $6I-A(D_\ell)$ by exactly $Q_{\mathcal C}(\vxi)$. All neighbours of the support lie in $D_\ell$ and the cross term is $2\sum_v\xi_v((6I-A(\mathcal C))\mathbf{h})_v=0$.

Now $\widetilde h(v)=q$ on $D_R$. Replace $D_R$ by $P_R$, use $q\mathbf{f}$ there and keep $\widetilde{\mathbf{h}}$ on the common annulus. These values agree on $\Gamma_R$. Write each disk form as the edge energy plus $\sum_v(6-d_Y(v))z_v^2$, where $Y=D_\ell$ or $P_\ell$. The annular terms, including the outer boundary terms on $\Gamma_\ell$, agree. The vertices of $\Gamma_R$ have degree six in both larger disks. The remaining contribution is $q^2$ at the apex for $D_R$ and $q^2Q_X(\mathbf{f})$ for $P_R$, since $f(v)=1$ outside and all defects lie inside $P_R$. The total change from the original form on $D_\ell$ is therefore at most
\[
 q(q-1)+q^2(Q_X(\mathbf{f})-1)=q^2Q_X(\mathbf{f})-q<0.
\]

For every $j\ge1$ the interior of $D_j$ is connected and its adjacency matrix has row sums at most six, with a strict inequality at $o$. Its spectral radius is therefore less than six by the Perron--Frobenius theorem. Since $6\mathbf{h}=A(\mathcal C)\mathbf{h}$, the restriction of $\mathbf{h}$ realizes $m_{D_\ell}(6,\mathbf{b}_*)$ for $\mathbf{b}_*=\mathbf{h}|_{\Gamma_\ell}$. Minimizing over the interior of $P_\ell$ gives
\[
 m_{D_\ell}(6,\mathbf{b}_*)-m_{P_\ell}(6,\mathbf{b}_*)\ge q-q^2Q_X(\mathbf{f})>0.
\]

For $s>\ell$, prescribe any nonzero $\mathbf{b}\ge\mathbf{0}$ on $\Gamma_s$ and let $\mathbf{u}$ be its minimizing extension to $D_s$ at $t=6$. Every boundary vertex has an interior neighbour, so $A_{IB}\mathbf{b}$ is nonzero and nonnegative. Connectivity of the interior and the series $(6I-A_I)^{-1}=\sum_{i\ge0}6^{-i-1}A_I^i$ give $\mathbf{u}>\mathbf{0}$ there. For adjacent interior vertices the two equations for $\mathbf{u}$ give $1/6\le u(v)/u(w)\le6$. Along paths from $o$ we obtain
\[
 6^{-j}\le u(v)/u(o)\le6^j \qquad(v\in D_j,\ j<s).
\]
For any sequence $s\to\infty$ and any such boundary data, a diagonal subsequence of $\mathbf{u}/u(o)$ thus converges on every fixed disk. Each vertex and its neighbours are eventually interior, so the limit solves the equation of Lemma~\ref{lem:coneprofile} and is positive and normalized. It must equal $\mathbf{h}$. In particular, $\mathbf{u}|_{\Gamma_\ell}/u(o)$ tends to $\mathbf{b}_*$ uniformly over the choices of $\mathbf{b}$. Otherwise a sequence staying a fixed distance from $\mathbf{b}_*$ would still have a subsequence converging to $\mathbf{b}_*$.

By continuity the strict comparison at $\mathbf{b}_*$ persists in a neighbourhood of $\mathbf{b}_*$. Fix one $s$ large enough for every normalized restriction to lie in this neighbourhood. Write $\mathbf{a}=\mathbf{u}|_{\Gamma_\ell}$. The restriction of $\mathbf{u}$ to $D_\ell$ minimizes the form there, since otherwise we could improve $\mathbf{u}$ while fixing the annulus. Keeping this annulus and minimizing inside $P_\ell$, we obtain by homogeneity
\[
 m_{D_s}(6,\mathbf{b})-m_{P_s}(6,\mathbf{b})
 \ge m_{D_\ell}(6,\mathbf{a})-m_{P_\ell}(6,\mathbf{a})>0 .
\]
The left side has a positive minimum $2\eta$ on the compact set $\{\mathbf{b}\ge\mathbf{0}:\|\mathbf{b}\|_2=1\}$. Both interior spectral radii are below six, so joint continuity gives a single $\varepsilon>0$ for which the difference is at least $\eta$ on this set whenever $|t-6|<\varepsilon$. Scaling $\mathbf{b}$ proves \eqref{eq:responsepositive}.
\end{proof}

For each compound cluster in \eqref{eq:types}, we now construct a trial
function satisfying the hypothesis $qQ_X(\mathbf{f})<1$ of
Proposition~\ref{prop:response}.

Let $X$ be a local limit as in Lemma~\ref{lem:coneend}, with a compound cluster $S$ from \eqref{eq:types}. Put $k=|S|$, $d=\diam_X(S)$ and $K=\sum_{v\in S}\kap(v)^2$. Then $\kap(S)=1$, $k\le K$ and $K\in\{3,5,7\}$. By Lemma~\ref{lem:coneend} with $b=d$, the disk $P_R$ with $R=(2k-1)d+2$ contains the entire $d$-neighbourhood of $S$ in its interior. Put $q=1+2H_R/9$. Since $\mathbf{h}=\one+\mathbf{P}$ and $2\alpha<2/9$, \eqref{eq:profile} gives $q\ge\max_{v\in D_R}h(v)$.

\begin{lemma}\label{lem:trial}
There is a function $\mathbf{f}$ on $X$ equal to one on and outside $\Gamma_R$ such that $q\Q_X(\mathbf{f})<1$.
\end{lemma}
\begin{proof}
Let $\mathbf{g}$ be an eventually constant function taking the value $a$ on a nonempty set $W\subseteq S$ and all its neighbours. Let $\mathbf{w}$ have entries $w_v=\kap(v)$ on $W$ and $w_v=0$ elsewhere, and put $m=\sum_{v\in W}\kap(v)^2$. Change $\mathbf{g}$ to $\mathbf{g}-a\mathbf{w}/7$. We have $((6I-A(X))\mathbf{g})_v=a\kap(v)$ for each $v\in W$. Also $\Q_X(\mathbf{w})=6m-2\sum_{uv\in E(X[W])}\kap(u)\kap(v)$. Expanding the difference, in which only terms meeting $W$ occur, gives
\[
 \begin{aligned}
 \Q_X(\mathbf{g})-\Q_X(\mathbf{g}-a\mathbf{w}/7)
 &=\frac{2a^2m}{7}-\frac{a^2}{49}\Q_X(\mathbf{w})\\
 &=\frac{a^2}{49}\left(8m+2\sum_{uv\in E(X[W])}\kap(u)\kap(v)\right)
 \ge a^2 j_m ,
 \end{aligned}
\]
where $j_m=(8m-\lfloor m^2/2\rfloor)/49$. Indeed, let $P_+$ and $P_-$ be the sums of the absolute values of the positive and negative deficits in $W$, respectively. Only edges joining opposite signs contribute negatively, and $P_++P_-\le m$ by integrality. Thus the doubled edge sum is an integer bounded below by $-2P_+P_-\ge-(P_++P_-)^2/2\ge-m^2/2$. We will use
\[
 49(j_1,j_2,j_3,j_4,j_5,j_6,j_7)=(8,14,20,24,28,30,32).
\]

Take a minimum spanning tree of the complete graph on $S$ with edge lengths given by graph distance in $X$. Its longest edge has length $t$, so $d\le(k-1)t$. By convexity of $1/u$, $\frac1{2j-1}\le\frac12\int_{j-1}^j du/u$ for $j\ge2$, whence $H_R-H_s\le\tfrac12\log(R/s)$ for $1\le s\le R$.

If $t=1$, apply the change to $\mathbf{g}=\one$ with $W=S$. Since $\Q_X(\mathbf{g})=\kap(S)=1$, we get $\Q_X(\mathbf{f})\le1-j_K$. For $K=3$ we have $R\le12$ and $q<3/2$, while for $K\ge5$ we have $R\le80$ and $q<2$, using $H_R\le1+\tfrac12\log R$. Thus $q(1-j_K)$ is bounded above by $\tfrac32\cdot\tfrac{29}{49}$ and $2\cdot\tfrac{21}{49}$, respectively, both less than one.

Suppose $t\ge2$. Deleting a longest edge splits $S$ into two sets $U,V$ at distance $t$, since a shorter crossing edge would improve the tree. As the integer deficits of the two parts sum to one, we may take $\kap(U)\ge1$ and $\kap(V)\le0$. Write
\[
 m=\sum_{v\in U}\kap(v)^2,\quad \delta=6|U|-\kap(U),\quad
 A=\kap(U)-j_m,\quad B=j_{K-m}-\kap(V).
\]
Then $\delta=\sum_{v\in U}d_X(v)$, and $A,B>0$ since $0<j_i<1$ for $1\le i\le7$. Put $s=t-1$ and $x=H_s-1$. Since $t\le2s$ and $k\le7$, we have $R/s\le 2(2k-1)(k-1)+2\le158$. Hence
\[
 q\le 1+\tfrac29(1+x+\tfrac12\log158)<\tfrac95+\tfrac29 x.
\]

For $s>1$, give $\mathbf{g}$ the value $a$ on the layers at distances zero and one from $U$, and value one at distances at least $s$. Use increment $(1-a)/[x(2j+1)]$ from layer $j$ to layer $j+1$ for $1\le j<s$. The increments sum to $1-a$ since $x=\sum_{j=1}^{s-1}(2j+1)^{-1}$. All defects outside $U$ have distance at least $t$ from $U$. Thus Lemma~\ref{lem:layers} bounds the number of edges between these layers by $\delta(2j+1)$. Adjacent vertices differ in distance by at most one, so the edge energy is at most
\[
 \sum_{j=1}^{s-1}\delta(2j+1)
 \left(\frac{1-a}{x(2j+1)}\right)^2
 =\frac{\delta(1-a)^2}{x}.
\]
The deficit term is $a^2\kap(U)+\kap(V)$. Every neighbour of $V$ has distance at least $s$ from $U$, and no edge joins $U$ to $V$. The changes on $U$ and $V$ therefore decrease the form by at least $a^2j_m+j_{K-m}$ in total. Taking $a=\delta/(\delta+Ax)$ gives
\[
 \Q_X(\mathbf{f})\le Aa^2-B+\delta(1-a)^2/x
 =\frac{A}{1+Ax/\delta}-B.
\]
For $s=1$, start from $\mathbf{g}=\one$. Only vertices of $U,V$ change, so any common neighbour retains value one. This gives the last bound with $x=0$. In both cases $\mathbf{f}$ differs from one only on $S$ and at distances less than $s$ from $U$. Since $s<t\le d$, the boundary condition follows.

We may assume $\Q_X(\mathbf{f})>0$. Put $D=A-B=1-j_m-j_{K-m}$. The last upper bound equals $(D-ABx/\delta)/(1+Ax/\delta)$, so $D-ABx/\delta>0$. Since the two positive indices $m,K-m$ sum to at least three and the $j_i$ increase, $D\le1-j_1-j_2=27/49<5/9$. Taking reciprocals yields
\[
 \frac1{\Q_X(\mathbf{f})}
 \ge \frac1D+\frac{A^2x}{\delta D(D-ABx/\delta)}
 \ge \frac1D+\frac{(1+B/D)^2}{\delta}x .
\]
If $\kap(U)\ge2$, then $\kap(V)\le-1$, so $B>1$ and $\delta\le6\cdot6-2=34$. The coefficient of $x$ exceeds $(1+9/5)^2/34>2/9$. If $m=1$, then $U$ consists of one vertex of deficit one. Thus $\delta=5$, $\kap(V)=0$ and $B\ge j_2=2/7$. The coefficient now exceeds $(1+2/7)^2/5>2/9$. In both cases $1/D>9/5$, whence $1/\Q_X(\mathbf{f})>q$.

It remains that $\kap(U)=1$ and $m>1$. As $m\equiv\kap(U)\pmod 2$, we have $m\ge3$ and $A\le1-j_3=29/49$. Since $\kap(V)=0$ and $V$ is nonempty, $V$ has at least two defects. Hence $B\ge2/7$, $|U|\le5$ and $\delta\le29$. It follows that
\[
 0<\Q_X(\mathbf{f})\le\frac{1}{1/A+x/\delta}-B
 \le\frac{29}{49+x}-\frac27.
\]
Since $q<2+2x/9$, the desired inequality follows from
\[
 1-\left(2+\frac{2x}{9}\right)\left(\frac{29}{49+x}-\frac27\right)
 =\frac{4(x-14)^2+x+413}{63(49+x)}>0.\qedhere
\]
\end{proof}

\Needspace{10\baselineskip}

\section{Restoring the order and excluding compound clusters}\label{sec:order}

Replacing finitely many fixed disks can change the order of the graph
by a bounded amount. To restore the prescribed order, we first vary the
lengths and directions of a fixed set of geodesic edges. We then transfer
vertex values between the two fine triangulations by interpolation on
individual faces.

\begin{theorem}\label{thm:order}
Fix $a>0$ and a nonnegative integer $S_0$. Let $F\in\T_m$ have twelve
vertices of degree five at pairwise graph distance at least $a\sqrt m$
and all other vertices of degree six. Let $\mathbf{x}$ be its positive unit
Perron vector. For all sufficiently large $m$, every five-valent vertex
$p$ satisfies \eqref{eq:apex} with $n$ replaced by $m$, and for each
integer $n$ with $|n-m|\le S_0$ there is an $F'\in\T_n$ with all
degrees in $\{5,6\}$ such that
\[
 |\rho(F')-\rho(F)|\le C_{a,S_0}\,m^{-9/8}/\log m .
\]
\end{theorem}

Rescale $M(F)$ to area one. Its twelve cone points have angle $5\pi/3$.
By \eqref{eq:metric}, the intrinsic distance between any two of them
after rescaling is at least
$a\sqrt m/(2\sqrt{\Area(M(F))})$. Since
$\Area(M(F))=(2m-4)\sqrt3/4$, this is bounded below by $b=b(a)>0$.

\begin{lemma}\label{ord:compact}
These normalized metrics have compact closure in the space of unit-area
flat spheres with twelve distinct cone points of angle $5\pi/3$. The
same holds with labels and a lattice direction modulo $\pi/3$.
\end{lemma}
\begin{proof}
By Alexandrov's realization theorem \cite[Theorem~1.2]{FillastreIzmestiev},
the sphere is the boundary of a convex polyhedron or the double of a convex
polygon. Its twelve cone points are precisely the vertices. Choose vertices
$u,v$ realizing the Euclidean diameter $D$ and let $h$ be the greatest
distance to the line $uv$. Project orthogonally onto the plane through
$u,v$ and a point at distance $h$ from this line. The projection contains
a triangle of area $Dh/2$, covered at least twice almost everywhere by the
two sides of the surface. Projection does not increase area, so $Dh\le1$.

Use $uv$ as an axis with coordinates $0,D$. By the diameter condition,
each vertex $z$ other than $u,v$ has axial coordinate $0<t<D$.
If $\vnu$ is a unit outer normal at $z$, then
$\vnu\cdot(u-z),\vnu\cdot(v-z)\le0$. Hence its axial component belongs to
$[-h/t,h/(D-t)]$. All these normals lie in a spherical band of area at
most $4\pi h/\min(t,D-t)$. The normal region has area equal to the
angle defect $\pi/3$. Indeed, if the face angles at $z$ are $\beta_i$,
the spherical polygon of normals has angles $\pi-\beta_i$, so its
spherical excess is $2\pi-\sum_i\beta_i$. For a doubled polygon the
normal region is a lune of area twice the exterior angle. It follows
that $\min(t,D-t)\le12h$.

In the plane section through $u,v,z$, the boundary arc from $u$ to $v$
on the side of $z$ is the graph of a nonnegative concave function of
height at most $h$. Its total vertical variation is at most $2h$.
Thus the part joining $z$ to the nearer axial endpoint has length at
most $\min(t,D-t)+2h\le14h$. On a doubled polygon use the segment in
one sheet. Two cone points must lie within intrinsic distance $14h$
of the same endpoint. Therefore $b\le28h$ and $D\le28/b$.

Translate the realizations into a fixed ball and triangulate their
polygonal faces by diagonals, treating the two sheets separately in
the doubled case. Pass to a subsequence on which the twelve labelled
vertices converge and the incidences of the triangles are fixed.
Let $K$ be the convex hull of the limiting points. The set of unit
outer normals at any limiting point $z$ has area at least $\pi/3$.
In fact, a direction outside this set strictly violates a supporting
inequality for some limiting vertex and eventually violates it for the
corresponding approximating vertices. Thus the upper limit of the
indicators of the old normal regions is bounded by the indicator of
the new one. Integrating and applying Fatou's lemma to the complementary
indicators proves the assertion. In particular, $z$ is extreme, since
at an interior point of a nontrivial segment in $K$ every supporting
normal is perpendicular to that segment.

The limit cannot be a single point, since the total area of the fixed
list of triangles is one. Suppose two labels converge to the same
extreme point $z$. Choose a linear functional uniquely maximized at $z$
on $K$ and cut just below its maximum, so the closed cap has diameter
less than $b/(2\pi)$. Such a functional exists by separating $z$ from
the convex hull of the other distinct limiting points. For all large
indices, the corresponding caps contain both labelled vertices strictly
above the cut and have diameter less than $b/\pi$. Otherwise two points
of the caps at distance at least $b/\pi$ would have limits in the
closed limiting cap, by passing to a subsequence.

For a three-dimensional hull, take a plane through the two vertices
and an interior point below the cut. The part of the section boundary
above the cut contains an arc joining the vertices on the surface.
Its length is at most the perimeter of the planar cap, hence at most
$\pi$ times the cap diameter. To see this bound, project the boundary
of a convex polygon onto a line. The sum of projected edge lengths is
twice the width in that direction. Integrating over directions in
$[0,\pi]$ gives twice the perimeter on the left, since
$\int_0^\pi|\cos t|\,dt=2$. The right side is at most $2\pi$
times the diameter. For a doubled polygon
use the segment on one sheet. In either case the intrinsic distance
is less than $b$, a contradiction.

The limiting vertices are therefore distinct extreme points, and no
three are collinear. The fixed gluing of triangles has a nondegenerate
limit of area one with the same cone angles. On each triangle the
affine map to its limit and its inverse have Lipschitz constants tending
to one. Comparing lengths of paths across the finitely many triangles
gives the same conclusion for the glued surfaces. A lattice direction
in one face has a convergent subsequence. Its class modulo $\pi/3$ is
well defined under parallel transport off the cone points, since loops
around the cone points generate the fundamental group of the punctured
sphere and each rotates directions by a multiple of $\pi/3$.
\end{proof}

We give a local version of Thurston's period construction \cite{Thurston},
keeping track of the integral coordinates needed to prescribe the number
of unit triangles. Call the triangles in the preceding realization
\emph{coarse faces}. We count the faces and edges in the two sheets of
a doubled polygon separately except along their common boundary.
Euler's formula gives twenty faces and thirty edges. To develop a
simply connected flat region, unfold its triangles in the plane,
continuing the coordinates across their common edges.

Fix one such coarse triangulation and put $\zeta=e^{i\pi/3}$,
$\mathcal O=\mathbb Z[\zeta]$. Give each coarse face positively oriented
Euclidean coordinates with an axis in the chosen lattice direction class.
Represent the displacement along edge $e$ by a complex number $z_{f,e}$ in the positive
boundary orientation of face $f$. The two orientations of a shared
edge are opposite, so
\[
 z_{g,e}=-\omega_{gf,e}z_{f,e},\qquad \omega_{gf,e}\in\langle\zeta\rangle.
\]
Fix one transition rotation per edge, even when two faces share more
than one edge. Their product around each vertex is a nonidentity
rotation, since the angle defect is $\pi/3$. Choose one complex variable
per edge, using either of its two displacements. The twenty face equations
$\sum_{e\subset\partial f}z_{f,e}=0$ are independent. Indeed, comparing
coefficients in a linear dependence gives $c_f=\omega_{gf,e}c_g$
across each edge. Going around a vertex forces all incident coefficients
to vanish, and the dual graph is connected.

The solution space $V$ therefore has complex dimension ten. Nearby
solutions give the same gluing of positively oriented nondegenerate
triangles. The cone angles vary continuously and are fixed modulo
$2\pi$ by the transition rotations, so they are unchanged. Conversely,
for a nearby gluing with these cone angles, choose a nearby frame on
one face and extend its direction class by parallel transport. Choose
the closest frames in this class on the remaining faces. The transition
rotations are then unchanged by discreteness. These coordinates,
including scale and direction, are the periods.

In the basis $1,\zeta$, multiplication by a sixth root of unity has
integer entries. The face equations thus give a rational real subspace
of dimension twenty. Clearing denominators in a rational basis shows
that $\Lambda=V\cap\mathcal O^{30}$ is a lattice of rank twenty.
For a period vector $\mathbf{z}\in V$ with successive complex edge coordinates $z_{f,1},z_{f,2},z_{f,3}$ on each
face $f$, put
\[
 q(\mathbf{z})=\frac{2}{\sqrt3}\sum_f
    \operatorname{Im}(\overline{z_{f,1}}z_{f,2}).
\]
The summand with its prefactor is the signed area of the face divided
by $\sqrt3/4$. For sides $a+b\zeta,c+d\zeta$ it equals $ad-bc$.
Thus $q$ is integral on $\Lambda$ and measures area in units of one
elementary triangle for the nearby gluings.

We verify that $q$ is nondegenerate. Suppose $\mathbf{x}\in V$ lies in the
radical of its real polarization. For $\mathbf{y}\in V$ put
\[
 T_{\mathbf{x}}(\mathbf{y})=\sum_f(\overline{x_{f,1}}y_{f,2}
            -\overline{x_{f,2}}y_{f,1}).
\]
Since $q(\mathbf{x}+\mathbf{y})-q(\mathbf{x})-q(\mathbf{y})=(2/\sqrt3)\operatorname{Im} T_{\mathbf{x}}(\mathbf{y})$, testing
against $\mathbf{y}$ and $i\mathbf{y}$ gives $T_{\mathbf{x}}(\mathbf{y})=0$. On each face choose corner
values $X_f(v)$ whose successive differences are the side vectors of $\mathbf{x}$.
Then
\[
 T_{\mathbf{x}}(\mathbf{y})=\sum_f\sum_{e=uv\subset\partial f}
      \overline{X_f(u)+X_f(v)}\,y_{f,e}.
\]
Indeed, translating all three corner values on a face leaves the sum
unchanged by closure of $\mathbf{y}$. Taking them to be
$0,x_{f,1},x_{f,1}+x_{f,2}$ and using $y_{f,3}=-y_{f,1}-y_{f,2}$
gives the identity.

The right side defines a linear functional on all thirty edge variables.
It vanishes on the common kernel $V$ of the face equations, so it is
a linear combination of those equations. If the coefficient for $f$
is $c_f$, subtract $\overline{c_f}/2$ from each of its three corner
values. This subtracts $c_f\sum_{e\subset\partial f}y_{f,e}$ from the
functional while preserving all corner differences. After these changes
the functional vanishes on the entire edge space. Comparing the two
contributions at $e=uv$ gives
\[
 X_g(u)+X_g(v)=\omega_{gf,e}(X_f(u)+X_f(v)).
\]
Taking the difference from $u$ to $v$ in both faces cancels the
orientation reversal, giving the same relation for the differences.
Thus each endpoint value transforms by $\omega_{gf,e}$. Transport
around a vertex forces its value to vanish. All side differences are
zero, so $\mathbf{x}=\mathbf{0}$.

For every sufficiently large $n$, the form $q$ represents $N=2n-4$
integrally in this fixed lattice. To see this, use the graph $B_n$ of
Lemma~\ref{lem:construction}. Transfer the coarse triangulation onto
$M(B_n)$ by an orientation-preserving piecewise linear homeomorphism
matching the twelve marks. Such a map exists since both surfaces are
triangulated spheres. One can first move the marks to distinct auxiliary
points, then to the prescribed points, moving one point at a time
inside a thin disk along a polygonal arc avoiding the other marks.

The transferred sides are polygonal arcs. Each open coarse face is
simply connected and flat, so it develops into the plane, with the
development extending to its boundary sectors. Choose lattice frames
in these developments. By rotating each frame through a multiple of
$\pi/3$, first match the prescribed $\omega_{gf,e}$ along a spanning
tree of the dual graph. The products around each mark already agree,
since the angles and orientations agree. Every simple dual cycle
bounds a union of dual faces. Multiplying their oriented boundary
products cancels the internal edges, since the rotations commute.
Thus the products also agree around the cycle formed by each remaining
edge and the tree path between its ends, forcing agreement on that edge.

The chord displacements of the arcs belong to $\mathcal O$, since
their endpoints develop to mesh vertices. They satisfy the edge and
face equations. The sum of the signed areas of the developed polygons
is $\Area(M(B_n))$, even if a development overlaps itself. Indeed,
subdivide each polygonal piece in each unit triangle, add the signed
triangle areas and cancel the internal edges in the boundary formula
for signed area. Replacing each arc by its chord preserves this sum.
The signed area of the loop formed by the arc and the reversed chord
occurs twice with opposite signs, since the two developments along
the arc differ by an orientation-preserving rigid motion. Hence
$q(\mathbf{z})=N$ for the resulting $\mathbf{z}\in\Lambda$, even if some chord triangles
are degenerate or negatively oriented.

Conversely, for integral periods whose normalized vector lies in the
neighbourhood of genuine triangles, place one corner of each developed
face at the origin. Changes of coordinates across sides are lattice
rotations followed by lattice translations. Thus the unit triangle
meshes agree across every side, even when the side cuts through unit
triangles. Around a marked point start the development along a lattice
ray. The two bounding rays of the sector of angle $5\pi/3$ match by
a lattice rotation, giving five unit sectors. The embedded charts
below ensure that the resulting mesh is simple.

\begin{lemma}\label{ord:matching}
Under the hypotheses of Theorem~\ref{thm:order}, put $R=\sqrt m$ and
$\varepsilon=m^{-1/8}$. For all sufficiently large $m$ and each
admissible $n$, there is a graph $F'\in\T_n$ with twelve five-valent
vertices and all other vertices of degree six, and a homeomorphism
$\Phi:M(F)\to M(F')$ matching the cone points. In corresponding
developed lattice frames $\Phi$ is affine on each coarse face with
linear part $I+O(\varepsilon)$ in the unit-edge metrics.
On each surface there are disjoint standard five-sector disks of
graph radius $\lfloor cR\rfloor$ at the tips. Outside their concentric
half-radius disks each vertex has an embedded flat lattice disk of
radius $c'R$. All constants may depend on $a,S_0$.
\end{lemma}
\begin{proof}
By Lemma~\ref{ord:compact}, finitely many period charts suffice to
cover the normalized family, each restricted to a compact subset of
a larger chart. Indeed, there are finitely many labelled incidence
patterns, and the preceding subsequence argument gives compact sets of
nondegenerate face shapes with their chosen direction classes. We may
take the larger charts to have compact closures consisting of
nondegenerate gluings. Fix an integer basis of each lattice and use
Euclidean distance in these coordinates. In a chosen chart the edge
displacements of $F$ form an integral vector $\mathbf{v}$, since the endpoints are mesh
vertices. Thus $q(\mathbf{v})=2m-4$ and $\mathbf{y}=\mathbf{v}/\sqrt{2m-4}$ lies in a fixed
compact subset of $q=1$. This slice differs from the unit-area slice
by a fixed scaling.

Set $N=2n-4$. The preceding construction gives an integral solution
of $q=N$, hence a solution over every $\mathbb Z_p$. Apply Sardari's
strong approximation theorem \cite[Theorem~1.2]{Sardari} with
congruence modulus one to $2q$, which has an integral symmetric
matrix in the chosen basis. Take target $2N$, centre $\mathbf{y}/\sqrt2$
on $2q=1$ and radius $r/\sqrt2$, where $r=N^{-1/8}$. For a
nondegenerate form in dimension at least five, the size condition
here is $2N\gg_\delta (r/\sqrt2)^{-4-\delta}$ for fixed $\delta>0$,
uniformly on each compact set of centres. The dimension is twenty
and we may take $\delta=1$, since $r^{-5}=o(N)$. The resulting
$\mathbf{w}\in\Lambda$ satisfies $q(\mathbf{w})=N$ and $\|\mathbf{w}/\sqrt N-\mathbf{y}\|\le r$.
For large $m$ the normalized vector is in the larger chart, since
the compact subset has positive distance from the complement of the
larger chart in the slice. Restoring the scale gives a sphere of area $N\sqrt3/4$
carrying the unit triangular mesh described above.

Map corresponding coarse faces affinely. The maps agree on common
edges because they match the endpoints, and give a homeomorphism
$\Phi$. If $M_1,M_2$ are the two matrices whose columns are the normalized
side vectors at corresponding corners, then $M_2-M_1=O(\varepsilon)$ by
linearity in the periods and $N=2m+O(1)$. The inverses are uniformly
bounded by nondegeneracy and compactness. In the unit-edge metrics,
\[
 D\Phi=\sqrt{\frac{N}{2m-4}}\,M_2M_1^{-1}
      =\bigl(1+O(m^{-1})\bigr)\bigl(I+(M_2-M_1)M_1^{-1}\bigr)
      =I+O(\varepsilon).
\]
The inverse satisfies the same estimate. Comparing lengths gives
a global Lipschitz bound $1+O(\varepsilon)$ in both directions.
When we unfold across a coarse edge, the two frames undergo the same
rotation, so the estimate for the linear part persists in the common
developments.

We verify the uniform sizes of the embedded disks. On both surfaces,
all coarse altitudes are at least $hR$ and the sines of all coarse
angles are at least $\sigma$, for some fixed $h,\sigma>0$ by
compactness. At each tip the incident sectors extend to radius $hR/2$
before meeting any opposite edge. Together they form an embedded
cone disk of angle $5\pi/3$. The disks of radius $hR/5$ are disjoint,
since the distance between distinct tips is at least $hR/2$.

A point at intrinsic distance at least $d>0$ from every tip has
an embedded flat disk of radius $\tau=\sigma d/8$. Indeed, take a
coarse face containing the point and use Euclidean distances within it.
If the point is at distance more
than $\tau$ from its sides, the disk lies in the face. Otherwise
choose a nearest side $e$ and a nearest point $b$ on $e$. Its
distances along $e$ to the two endpoints are at least $d-\tau$.
On unfolding the two faces incident with $e$, the distance from $b$
to the line of any other side of either face is at least
$\sigma(d-\tau)>2\tau$. Thus the open disk of radius $2\tau$ about $b$
meets no other side and contains the required open disk. This argument
also applies if the same two faces share another edge.

For $d=hR/10$ these two types of charts contain every point with
a margin proportional to $R$. Hence each unit triangle and each
vertex star of the mesh lies in a standard flat or cone chart. In
particular there are no loops or parallel edges. The mesh on the new
sphere has $N$ faces by area, so Euler's formula gives $N/2+2=n$
vertices. The twelve tips have degree five and every other vertex
has degree six. This gives $F'$. Taking $0<c<h/10$ ensures that
the graph disks of radius $\lfloor cR\rfloor$ are standard, since
every path of that length from a tip stays in its cone chart. Outside
their concentric half-radius disks, \eqref{eq:metric} gives intrinsic
distance $\Omega(R)$ from every tip. Applying the flat disk estimate
again proves the lemma.
\end{proof}

\begin{proof}[Proof of Theorem~\ref{thm:order}]
In Lemma~\ref{ord:matching} each vertex in a half-radius cone disk
has a graph ball of radius proportional to $R$ in the full disk.
At all other vertices inscribe a lattice square in the flat disk as
in the proof of Lemma~\ref{lem:poincare}. Thus $F$ satisfies the
hypotheses of Lemma~\ref{lem:gridvariance} with $h=R$ and contains
the required disjoint cone disks. Proposition~\ref{prop:constructiongap}
gives \eqref{eq:apex} at every five-valent vertex.

Let $X,Y$ be $F,F'$ in either order and write $\Phi$ for the map from
$M(X)$ to $M(Y)$, using its inverse if necessary. For a vector $\mathbf{u}$ on
$Y$, extend its values affinely over each unit face to give $U$. Define a vector $\mathbf{v}$ on $X$ by
\[
 v_z=U(\Phi(z))=\sum_y b_{zy}u_y\qquad (z\in V(X)).
\]
The weights are the barycentric coordinates in a face containing
$\Phi(z)$, extended by zero. Each row is nonnegative, sums to one
and has at most three nonzero entries. The definitions agree along
shared edges. We prove
\begin{equation}\label{ord:transfer}
 \E_X(\mathbf{v})\le(1+C\varepsilon)\E_Y(\mathbf{u}),\qquad
 \|\mathbf{v}\|_2^2\ge(1-C\varepsilon)\|\mathbf{u}\|_2^2-C\E_Y(\mathbf{u}).
\end{equation}

Use intrinsic distances with unit edges. If $z$ is outside sufficiently
large fixed neighbourhoods of the tips, both $z$ and $\Phi(z)$ have
flat lattice disks of radius ten by the flat disk estimate and the
Lipschitz bound for $\Phi^{-1}$. Use corresponding lattice frames
on these disks. For $|\mathbf{t}|\le4$,
\[
 \Phi(z+\mathbf{t})=\Phi(z)+\mathbf{t}+O(\varepsilon |\mathbf{t}|).
\]
Indeed, the image of the segment lies in the target chart, and subdividing
at the coarse edges gives an error bounded by $C\varepsilon$ times
the sum of the subsegment lengths.

Near a tip, develop the two coarse stars from corresponding initial
faces in their lattice frames. Choose lifts of the polar angles of the
first corresponding sides differing by $O(\varepsilon)$. The common
transition rotations preserve the estimate $I+O(\varepsilon)$ on each
successive sector. Hence the lifted angles of corresponding rays differ
by $O(\varepsilon)$ and their radial lengths have ratio
$1+O(\varepsilon)$. Equal polar coordinates define a single cone
isometry $\Psi$, since both total angles are $5\pi/3$. This isometry
preserves the lattices because the initial frames have lattice axes
at the tips. On every fixed disk about the tip, including the stars
under consideration, $\Phi$ differs from $\Psi$ by $O(\varepsilon)$ in
intrinsic distance. The same holds for $\Phi^{-1}$ and $\Psi^{-1}$.

Let $b'_{yz}$ denote the reverse weights obtained from $\Phi^{-1}$.
If either weight is nonzero then $y$ and $\Phi(z)$ are within
distance two for large $m$. For any fixed radius there are boundedly
many $z$ whose images lie within that radius of $y$. In fact the
inverse Lipschitz bound places all such $z$ at bounded intrinsic
distance from one another, so \eqref{eq:metric} and the degree bound
give the assertion. In a flat chart $b_{zy}$ is the value at
$\Phi(z)-y$ of the piecewise affine lattice function equal to one at
zero and zero at all other vertices. This function is even by central
symmetry and Lipschitz, with a uniform bound on each unit face. Since
$\Phi^{-1}(y)-z=y-\Phi(z)+O(\varepsilon)$, we have
$|b_{zy}-b'_{yz}|\le C\varepsilon$. Near a tip the same bound holds
because the barycentric functions are again uniformly Lipschitz and
both weights differ from $\mathbf1_{\{y=\Psi z\}}$ by $O(\varepsilon)$.
Summing over the bounded set of relevant $z$ gives
\[
 \sum_z b_{zy}=\sum_z b'_{yz}+O(\varepsilon)=1+O(\varepsilon).
\]

Let $E_z$ be the sum of squared differences of $\mathbf{u}$ on edges with
both endpoints within distance five of $\Phi(z)$. The same multiplicity
bound gives $\sum_z E_z\le C\E_Y(\mathbf{u})$. On any unit face meeting the
disk of radius three about $\Phi(z)$, the slope of $U$ is at most
$C\sqrt{E_z}$, since its two directional derivatives along the sides
at one corner are edge differences. Write
$G_Y(\mathbf{u};y)=\sum_{w\sim y}(u_w-u_y)^2$ and similarly for $X$.
In a flat chart, for each of the six unit directions $\mathbf{e}$,
\[
 v_{z+\mathbf{e}}-v_z=\sum_y b_{zy}(u_{y+\mathbf{e}}-u_y)+O(\varepsilon\sqrt{E_z}).
\]
Indeed, translating the face by $\mathbf{e}$ preserves the weights, and the
slope bound controls the error between $\Phi(z)+\mathbf{e}$ and $\Phi(z+\mathbf{e})$.
The sum uses only vertices with positive weight. Its absolute value
is at most $\sqrt{E_z}$, so squaring costs an error $O(\varepsilon E_z)$.
Weighted Cauchy--Schwarz and summation over the directions give
\[
 G_X(\mathbf{v};z)\le\sum_y b_{zy}G_Y(\mathbf{u};y)+C\varepsilon E_z.
\]
Near a tip, $v_{z'}=u_{\Psi z'}+O(\varepsilon\sqrt{E_z})$ throughout the
star of $z$. Since $\Psi$ matches the stars, we obtain the upper bound
$G_Y(\mathbf{u};\Psi z)+C\varepsilon E_z$. This implies the same weighted bound
because $G_Y(\mathbf{u};\Psi z)\le E_z$ and $b_{z,\Psi z}\ge1-C\varepsilon$.
Summing over $z$ counts each edge twice, so the column sums give
\[
 2\E_X(\mathbf{v})\le(1+C\varepsilon)\,2\E_Y(\mathbf{u})+C\varepsilon\sum_z E_z.
\]
For the norm, the three vertices of a face are pairwise adjacent, so
\[
 \sum_y b_{zy}u_y^2-v_z^2
 =\tfrac12\sum_{y,w}b_{zy}b_{zw}(u_y-u_w)^2\le E_z .
\]
Summing and using the lower bound for the column sums proves
\eqref{ord:transfer}.

Finally, let $\mathbf{u}$ be the positive unit Perron vector of $Y$.
Both graphs are connected and nonregular with maximum degree six.
Hence $6-\rho(X)$ and $6-\rho(Y)$ are positive, and
Proposition~\ref{prop:universal} bounds both by $C/(m\log m)$.
By \eqref{eq:form},
\[
 6-\rho(Y)=\E_Y(\mathbf{u})+\sum_{p\in S(Y)}u_p^2.
\]
Thus $\E_Y(\mathbf{u})\le6-\rho(Y)=O(1/(m\log m))$. As
$\varepsilon=m^{-1/8}$, \eqref{ord:transfer} gives
$\|\mathbf{v}\|_2^2\ge1-C\varepsilon$. The map $\Phi$ matches the
twelve tips, so their squared entries have the same sum on both graphs.
The Rayleigh principle and the energy estimate in \eqref{ord:transfer}
therefore give
\[
 (6-\rho(X))(1-C\varepsilon)
 \le\mathbf{v}^{\mathsf T}(6I-A(X))\mathbf{v}
 \le(1+C\varepsilon)(6-\rho(Y)).
\]
Dividing by $1-C\varepsilon$ and subtracting $6-\rho(Y)$ gives
\[
 \rho(Y)-\rho(X)\le C\varepsilon(6-\rho(Y))
                  \le C\varepsilon/(m\log m).
\]
Interchanging $X$ and $Y$ yields
$|\rho(F')-\rho(F)|=O(\varepsilon/(m\log m))$, as required.
\end{proof}

\Needspace{7\baselineskip}
We now combine Proposition~\ref{prop:response}, Lemma~\ref{lem:trial}
and Theorem~\ref{thm:order} to exclude compound clusters.

\begingroup
\setlength{\emergencystretch}{4em}

\begin{proof}[Proof of Theorem~\ref{thm:degrees}]
We first show that for some fixed $\epsilon>0$ and all sufficiently
large orders, every graph in the stated interval has all degrees in
$\{5,6\}$. Otherwise, taking $\epsilon=1/j$ successively, we can
choose $n_j>n_{j-1}$ and $G_j\in\T_{n_j}$ with a degree outside
this pair and
\[
 0\le n_j(\log n_j)^2\bigl(\rho(G_j)-\rho(n_j)\bigr)\le1/j .
\]
Subtracting this spectral difference from $6-\rho(n_j)$ and using
Theorem~\ref{thm:main} gives \eqref{eq:near} with a fixed $K$ and
$\rho(G_j)<6$ for large $j$. By Theorem~\ref{thm:stability} there
are twelve clusters of bounded diameter, at pairwise distance at
least $a\sqrt{n_j}$ for a fixed $a>0$. A singleton cluster has
deficit one and thus consists of a five-valent vertex. Since $G_j$
has another degree besides five and six, at least one cluster is
compound. Number such a cluster first in each graph. Pass to a
subsequence on which all twelve degree multisets are fixed and take
simultaneous rooted limits as in Section~\ref{sec:cone}. The first
limit retains its compound cluster since every mark lies at bounded
distance from the root.

Fix a compound limit $X$. For each fixed outer layer, the disk it
bounds and its collar occur in $G_j$ for all sufficiently large $j$
by Lemma~\ref{lem:coneend}. Its interior adjacency matrix is a
principal submatrix of $A(G_j)$, so its spectral radius is at most
$\rho(G_j)<6$. The index from which the disk occurs may depend on
the layer. This suffices to verify the interior hypothesis of
Proposition~\ref{prop:response} for every layer of $X$. By
Lemma~\ref{lem:trial} and Proposition~\ref{prop:response} we may
therefore fix a compound disk $P$ and a standard disk $D$ with
common boundary $B$ satisfying \eqref{eq:responsepositive}. At each
singleton limit use the same fixed standard disk for $P$ and $D$.
There are only twelve choices, so all the selected disks $P$ with
their collars occur simultaneously in $G_j$ for large $j$. They
are disjoint by cluster separation.

Replace each $P$ in $G_j$ by its matching $D$ and call the result
$F_j$. Its order is
$m_j=n_j+\sum_{(P,D)}(|I_D|-|I_P|)$, where the sum is fixed on the
subsequence. The boundary cycles have no chords, and the matching
collars ensure that each seam vertex has the same star as on the
standard cone. Gluing the disks therefore gives a simple spherical
triangulation whose only defects are the twelve five-valent apices.
The distance between any two apices is at least $a'\sqrt{m_j}$ for
some $a'>0$. Indeed, take a shortest path between them. Replace
each passage through the interior of a new disk by a boundary arc
and join the first and last boundary vertices to marks in the two
original end disks. Since the path visits each boundary vertex at
most once and the disks have fixed size, this gives a walk between
two distinct original clusters of length at most the path length
plus a constant. Now use $m_j=n_j+O(1)$.

Let $\lambda=\rho(F_j)$ and let $\mathbf{x}$ be its positive unit Perron
vector. The average degree and nonregularity give
$6-12/m_j\le\lambda<6$, so $\lambda\to6$. For each boundary $B$ write $\mathbf{x}_B=\mathbf{x}|_B$.
On $G_j$ define $\mathbf{y}$ by setting $y_v=x_v$ at
all common vertices outside the disk interiors. In each $P$ take
the minimizing extension for $m_P(\lambda,\mathbf{x}_B)$. The interior
spectral radii of all the fixed disks $P,D$ are below six. For $D$
this follows also from connectivity of its interior and the row sum
bound with strict inequality near the boundary. Thus for large $j$,
$\lambda$ exceeds every interior spectral radius and lies in all
the intervals in \eqref{eq:responsepositive} for the compound disks.
The extension maps depend continuously on $\lambda$ near six, so
$\|\mathbf{y}_{I_P}\|_2\le C_P\|\mathbf{x}_B\|_2$. Hence $\|\mathbf{y}\|_2^2=O(1)$.

By the Perron equation, $\mathbf{x}$ itself is the minimizing extension in
each $D$. Subtract the form for $\lambda I-A(G_j)$ at $\mathbf{y}$ from
that for $\lambda I-A(F_j)$ at $\mathbf{x}$, which equals zero. The exterior
terms cancel because both the edges and the values there coincide.
The boundary vertex and edge terms of corresponding disks agree as
well. Thus
\[
 \mathbf{y}^{\mathsf T}(A(G_j)-\lambda I)\mathbf{y}
 =\sum_{(P,D)}\bigl[m_D(\lambda,\mathbf{x}_B)-m_P(\lambda,\mathbf{x}_B)\bigr].
\]
Unchanged disks contribute zero. Since $\mathbf{x}_B>\mathbf{0}$, each compound disk
contributes at least $\eta_P\|\mathbf{x}_B\|_2^2$ by \eqref{eq:responsepositive}.
For adjacent $v,w$ the Perron equation gives $x_w\ge x_v/\lambda$.
Following a fixed path of length $s$ from the apex $p$ of $D$ to
$B$ gives $\|\mathbf{x}_B\|_2\ge6^{-s}x_p$. By Theorem~\ref{thm:order} and
\eqref{eq:apex}, $x_p\ge c/(\sqrt{m_j}\log m_j)$. At least one
disk is compound. The Rayleigh principle now yields
\[
 \rho(G_j)-\rho(F_j)
 \ge\frac{\mathbf{y}^{\mathsf T}(A(G_j)-\lambda I)\mathbf{y}}{\|\mathbf{y}\|_2^2}
 \ge\frac{c_*}{m_j(\log m_j)^2},
\]
where $c_*>0$ is fixed on this subsequence.

Choose $S_0$ bounding $|n_j-m_j|$. Theorem~\ref{thm:order} with
separation constant $a'$ gives $F'_j\in\T_{n_j}$ satisfying
$|\rho(F'_j)-\rho(F_j)|=O(m_j^{-9/8}/\log m_j)$. As
$\rho(n_j)\le\rho(F'_j)$, it follows that
\[
 \rho(G_j)-\rho(n_j)
 \ge \rho(G_j)-\rho(F_j)-|\rho(F'_j)-\rho(F_j)|.
\]
After multiplication by $m_j(\log m_j)^2$, the last term is
$O(m_j^{-1/8}\log m_j)=o(1)$. Since
$n_j(\log n_j)^2/[m_j(\log m_j)^2]\to1$, the limit inferior of
$n_j(\log n_j)^2(\rho(G_j)-\rho(n_j))$ is at least $c_*>0$.
This contradicts the choice of $G_j$.

Fix the resulting $\epsilon$. As at the start of the proof,
Theorem~\ref{thm:main} implies \eqref{eq:near} with a fixed $K$ for
every graph in the stated interval. Each nonzero deficit is now one.
Thus the twelve clusters of total deficit one in
Theorem~\ref{thm:stability} are singletons, with the required separation.
Every other vertex has degree six, and such vertices exist for $n>12$.
\end{proof}
\endgroup

\Needspace{8\baselineskip}

\section{Concluding remarks}\label{sec:remarks}

Theorem~\ref{thm:degrees} determines the degree sequence of every
minimizer of sufficiently large order. It leaves open how the twelve
vertices of degree five are arranged. Write $\widehat M(G)$ for
$M(G)$ rescaled to area one. By Lemma~\ref{ord:compact}, every
sequence of minimizers of increasing order has a subsequence whose
rescaled surfaces converge to a flat sphere with twelve distinct cone
points. In a companion paper~\cite{II} we identify the limit and,
for an infinite set of orders, determine the minimizing graph.

Let $I$ be the boundary of a regular icosahedron of surface area one,
with its intrinsic distance. For integers $p\ge q\ge0$ with $p>0$,
let $T_{p,q}$ denote the Goldberg--Coxeter triangulation dual to the
icosahedral fullerene with Coxeter coordinates $(p,q)$~\cite[\S2]{GM}.
It has $10(p^2+pq+q^2)+2$ vertices, and $\widehat M(T_{p,q})$ is
isometric to $I$.

\Needspace{10\baselineskip}
\begin{theorem}[{\cite[Theorem~1.2]{II}}]\label{thm:companion}
There are absolute constants $c,C>0$ such that the following hold
for all sufficiently large $n$.

\textup{(i)} For every $G\in\T_n$ with $\rho(G)=\rho(n)$, there is a
homeomorphism $f\colon I\to\widehat M(G)$ taking the twelve vertices
of $I$ onto the twelve vertices of degree five in $G$. Both $f$ and
$f^{-1}$ have Lipschitz constant at most $1+Cn^{-3/8}$.

\textup{(ii)} Suppose that $n$ admits a representation
\[
 n=10(p^2+pq+q^2)+2,\qquad p,q\in\mathbb Z,\quad p\ge q\ge0,\quad p>0.
\]
Choose $(p^*,q^*)$ to maximize $q/p$ among all such representations.
Then $T_{p^*,q^*}$ is the unique minimizer in $\T_n$ up to isomorphism.
Moreover, for every $G\in\T_n$ outside the Goldberg--Coxeter family
and every Goldberg--Coxeter triangulation $T$ of order $n$,
\[
 \rho(G)-\rho(T)\ge \frac{c}{n^2(\log n)^2}.
\]
\end{theorem}

The degree and separation estimates in Theorem~\ref{thm:degrees}
and the compactness result in Lemma~\ref{ord:compact} provide the
starting point for~\cite{II}. The framework for spectral comparison
in that paper is independent of the proofs of these two results.
A reduction of the Perron equation to a matrix of order twelve
relates the spectral radius to the positions of the five-valent
vertices. The ordering of the Goldberg--Coxeter triangulations by
spectral radius~\cite[Theorem~6.1]{II} is proved without using any
result of the present paper. The two approaches are distinct, and
the proof in~\cite{II} is substantially longer. We therefore present
the results in separate papers so that each argument is easier to
follow.

\Needspace{5\baselineskip}
The following example illustrates why part~\textup{(i)} alone cannot
determine the minimizer. For every integer $k\ge1$, the graphs
$T_{7k,0}$ and $T_{5k,3k}$ both have $490k^2+2$ vertices. Their
rescaled surfaces are isometric to $I$, yet the minimum graph
distances between distinct vertices of degree five are $7k$ and
$8k$, respectively~\cite[\S2]{GM}. For $k=1$ a direct calculation
with two quotient matrices gives $\rho(T_{5,3})<\rho(T_{7,0})$.

Put $\zeta=e^{i\pi/3}$, $\Lambda=\mathbb Z[\zeta]$ and
$\alpha=p+q\zeta$. In an oriented development place an original
icosahedral vertex at $0$ and a side along $\alpha$. The fine vertices
lie in $\Lambda$ and each original face is an elementary triangle of
the coarser lattice $\alpha\Lambda$. Label a vertex by its residue
modulo $\alpha\Lambda$, up to multiplication by powers of $\zeta$.
The label is independent of the development, since the transition
maps preserve both lattices and have linear part a power of $\zeta$.
Only original vertices have label zero, as an elementary coarse
triangle contains no further point of the coarse lattice.

In both cases $|\alpha|^2=49$, so there are $49$ residues. Two
lattice points differ by an element of $\alpha\Lambda$ precisely when
their products with $\overline\alpha$ agree modulo $49\Lambda$.
In the basis $1,\zeta$ the residue test and rotation are therefore
\[
 C(a,b)=\big((p+q)a+qb,\,pb-qa\big)\pmod{49},\qquad
 D(a,b)=(-b,a+b).
\]
For each representative below, compute $C(D^j(a,b))$ for $0\le j<6$.
The lexicographically least pairs, with entries in $\{0,\ldots,48\}$,
are listed in the first two rows below the representatives. They
are distinct within each row. Each nonzero orbit has size six, since
$|\zeta^j-1|^2\in\{1,3,4\}$ for $1\le j\le5$. Indeed, each such norm
is coprime to $49$, so multiplication by $\zeta^j-1$ is invertible
modulo $\alpha\Lambda$ (multiply by the conjugate and invert the
integer norm modulo $49$). This accounts for $1+8\cdot6=49$ residues.

For each nonzero label add the six steps $D^j(1,0)$ to its
representative and reduce by the same test. A change of representative
merely permutes the steps. At label zero there are five neighbours,
all in the class of $1$.

Number the columns from $0$ to $8$. With $(a,b)$ denoting $a+b\zeta$,
the entries in the last two rows list the neighbour labels with
multiplicity.
\[
\begingroup
\setlength{\arraycolsep}{2.4pt}
\begin{array}{c|ccccccccc}
 & (0,0)&(1,0)&(2,0)&(1,1)&(3,0)&(2,1)&(1,2)&(1,3)&(2,2)\\ \hline
 (7,0)&(0,0)&(0,7)&(0,14)&(7,7)&(0,21)&(7,28)&(7,14)&(7,21)&(14,14)\\
 (5,3)&(0,0)&(3,5)&(6,10)&(2,36)&(9,15)&(1,18)&(7,28)&(12,20)&(4,23)\\ \hline
 (7,0)&11111&011233&133456&112256&245677&234678&234578&445688&567788\\
 (5,3)&11111&011233&133456&112256&256778&234688&234578&446778&455678
\end{array}
\endgroup
\]
For example, $011233$ means one neighbour of label $0$, two of
label $1$, one of label $2$ and two of label $3$. Let $B_{p,q}(i,j)$
be the multiplicity of $j$ in the list for label $i$. All labels are
reachable from $0$, so the partition is equitable with nine nonempty
cells. Since the graph is connected, its quotient $B_{p,q}$ is
irreducible. Assigning the $i$th coordinate of its positive Perron
vector to every vertex in cell $i$ gives a positive eigenvector of the
graph. Hence $\rho(B_{p,q})=\rho(T_{p,q})$.

For $B=B_{p,q}$ write $\chi_{p,q}(x)=\det(xI-B)=\sum_{j=0}^9 c_jx^{9-j}$.
Using Newton's identities $c_0=1$ and
$jc_j=-\sum_{i=1}^j c_{j-i}\operatorname{tr}(B^i)$ gives
\[
 \chi_{5,3}(x)-\chi_{7,0}(x)=6x^2-30x-35.
\]
For verification, the common terms of degree at least three are
\[
 x^9-5x^8-26x^7+81x^6+300x^5-202x^4-1065x^3.
\]
The coefficients of $x^2,x,1$ are $(-302,846,485)$ for $(5,3)$
and $(-308,876,520)$ for $(7,0)$.

Let $r=\rho(T_{5,3})$. Applying the Rayleigh principle to $A^2$ with
the all-ones vector gives
\[
 r^2\ge\frac{12\cdot5^2+480\cdot6^2}{492}
     =36-\frac{11}{41}>\left(6-\frac1{42}\right)^2.
\]
The polynomial $6x^2-30x-35$ is increasing for $x\ge6-1/42$ and
equals $1/294$ at the left endpoint. Since $\chi_{5,3}(r)=0$, we
have $\chi_{7,0}(r)=-(6r^2-30r-35)<0$. This monic
polynomial tends to $+\infty$ as $x\to+\infty$, so it has a real
root larger than $r$. Hence $\rho(T_{7,0})=\rho(B_{7,0})>r$.

This calculation compares only two graphs. Since
Theorem~\ref{thm:companion} gives no explicit threshold, the question
whether $\rho(T_{5,3})=\rho(492)$ remains open. For orders with no
representation as in part~\textup{(ii)}, a general characterization
of the minimizers is also open.

\section*{Acknowledgments}
The first author was supported by the Natural Science Foundation of Shanghai (No. 25ZR1402390).
The second author was supported by the National Research Foundation of Korea (NRF) grant funded by the Korea government (MSIT) (No. RS-2025-23523950).
The third author was supported by the National Natural Science Foundation of China (No. 12571369) and the Stability Support Program
for Basic Research (No. WZJC202601003).
Generative AI tools were used in the preparation of this paper for exploring candidate proof strategies, drafting and condensing the exposition, language refinement, checking calculations, computational verification of examples (including the quotient matrices in Section 4), and symbolic computations. 
The authors take full responsibility for the proofs and computations in this paper.


\begin{thebibliography}{99}
\setlength{\itemsep}{0.35\baselineskip plus 1pt minus 1pt}

\bibitem{BR}
B. N. Boots and G. F. Royle,
A conjecture on the maximum value of the principal eigenvalue of a planar graph,
Geogr. Anal. \textbf{23} (1991), 276--282.

\bibitem{BM5}
G. Brinkmann and B. D. McKay,
Construction of planar triangulations with minimum degree 5,
Discrete Math. \textbf{301} (2005), 147--163.

\bibitem{BS}
R. A. Brualdi and E. S. Solheid,
On the spectral radius of complementary acyclic matrices of zeros and ones,
SIAM J. Algebraic Discrete Methods \textbf{7} (1986), 265--272.

\bibitem{CV}
D. Cao and A. Vince,
The spectral radius of a planar graph,
Linear Algebra Appl. \textbf{187} (1993), 251--257.

\bibitem{CZ}
Z. Chen and X.-D. Zhang,
The saturated spectral radius for complete graphs, arXiv:2609.12612.

\bibitem{CGM}
S. M. Cioab\u{a}, V. Gupta and C. Marques,
On the minimum spectral radius of connected graphs of given order and size,
Spec. Matrices \textbf{12} (2024), Article 20240027.

\bibitem{CS}
L. Collatz and U. Sinogowitz,
Spektren endlicher Grafen,
Abh. Math. Sem. Univ. Hamburg \textbf{21} (1957), 63--77.

\bibitem{EZ}
M. N. Ellingham and X. Zha,
The spectral radius of graphs on surfaces,
J. Combin. Theory Ser. B \textbf{78} (2000), 45--56.

\bibitem{FLS}
L. Fang, H. Lin and Y. Shi,
Extremal spectral results of planar graphs without vertex-disjoint cycles,
J. Graph Theory \textbf{106} (2024), 496--524.

\bibitem{FillastreIzmestiev}
F. Fillastre and I. Izmestiev,
A remark on spaces of flat metrics with cone singularities of constant sign curvatures,
S\'emin. Th\'eor. Spectr. G\'eom. \textbf{34} (2016--2017), 65--92.

\bibitem{GM}
J. Goedgebeur and B. D. McKay,
Fullerenes with distant pentagons,
MATCH Commun. Math. Comput. Chem. \textbf{74} (2015), 659--672.

\bibitem{Hofmeister}
M. Hofmeister,
Spectral radius and degree sequence,
Math. Nachr. \textbf{139} (1988), 37--44.

\bibitem{Hong88}
Y. Hong,
A bound on the spectral radius of graphs,
Linear Algebra Appl. \textbf{108} (1988), 135--139.

\bibitem{Hong93}
Y. Hong,
Bounds of eigenvalues of graphs,
Discrete Math. \textbf{123} (1993), 65--74.

\bibitem{KKKO}
J. Kim, S.-J. Kim, A. V. Kostochka and S. O,
The minimum spectral radius of $K_{r+1}$-saturated graphs,
Discrete Math. \textbf{343} (2020), Article 112068.

\bibitem{KDSS}
K. Kosti\'c, Z. Dra\v{z}i\'c, A. Savi\'c and Z. Stani\'c,
Variable neighbourhood search for connected graphs of fixed order and size with minimal spectral radius,
Kuwait J. Sci. \textbf{51} (2024), Article 100142.

\bibitem{LN}
H. Lin and B. Ning,
A complete solution to the Cvetkovi\'{c}--Rowlinson conjecture,
J. Graph Theory \textbf{97} (2021), 441--450.

\bibitem{LNW}
L. Liu, B. Ning and Y. Wang,
A complete solution to the Boots--Royle/Cao--Vince conjecture,
\href{https://arxiv.org/abs/2607.19268}{arXiv:2607.19268} (2026).

\bibitem{O}
S. O,
The minimum spectral radius of maximal outerplanar graphs,
\href{https://arxiv.org/abs/2609.33333}{arXiv:2609.33333} (2026).

\bibitem{Reti}
T. R\'{e}ti,
Graph irregularity and a problem raised by Hong,
Acta Polytech. Hung. \textbf{15} (2018), no.~6, 27--43.

\bibitem{Sardari}
N. T. Sardari,
Optimal strong approximation for quadratic forms,
Duke Math. J. \textbf{168} (2019), 1887--1927.

\bibitem{SW}
A. J. Schwenk and R. J. Wilson,
On the eigenvalues of a graph,
in L. W. Beineke and R. J. Wilson (eds.), Selected Topics in Graph Theory,
Academic Press, 1978, pp.~307--336.

\bibitem{Stev}
D. Stevanovi\'{c},
Spectral Radius of Graphs, Academic Press, 2015.

\bibitem{TT}
M. Tait and J. Tobin,
Three conjectures in extremal spectral graph theory,
J. Combin. Theory Ser. B \textbf{126} (2017), 137--161.

\bibitem{Taylor}
M. E. Taylor,
Introduction to Complex Analysis,
Graduate Studies in Mathematics, vol.~202,
American Mathematical Society, Providence, RI, 2019.

\bibitem{Thurston}
W. P. Thurston,
Shapes of polyhedra and triangulations of the sphere,
Geom. Topol. Monogr. \textbf{1} (1998), 511--549.

\bibitem{WHL}
X. Wang, X. Huang and H. Lin,
On the spectral extremal problem of planar graphs,
Comput. Appl. Math. \textbf{44} (2025), Article 411.

\bibitem{II}
Z. Lou, S. O and M. Zhai,
Minimal spectral radius of maximal planar graphs--II,
manuscript.
\end{thebibliography}
\end{document}